\documentclass[11pt]{amsart}
\usepackage[margin=1.1in]{geometry}
\usepackage{amsmath,amssymb,amsthm,mathtools}
\usepackage{booktabs}
\usepackage{graphicx}
\usepackage{enumitem}
\usepackage[colorlinks=true,linkcolor=blue,citecolor=blue,urlcolor=blue]{hyperref}

\newtheorem{theorem}{Theorem}[section]
\newtheorem{proposition}[theorem]{Proposition}
\newtheorem{lemma}[theorem]{Lemma}
\newtheorem{corollary}[theorem]{Corollary}
\theoremstyle{definition}
\newtheorem{definition}[theorem]{Definition}
\theoremstyle{remark}
\newtheorem{remark}[theorem]{Remark}

\numberwithin{equation}{section}
\numberwithin{table}{section}
\numberwithin{figure}{section}

\newcommand{\N}{\mathbb{N}}
\newcommand{\R}{\mathbb{R}}
\newcommand{\E}{\mathbb{E}}
\renewcommand{\P}{\mathbb{P}}
\newcommand{\Var}{\operatorname{Var}}
\newcommand{\dto}{\xrightarrow{\ d\ }}
\newcommand{\tN}{t_{N,\theta}}
\newcommand{\tauN}{\tau_{N,\theta}}
\newcommand{\wst}{w^{*}_N}
\newcommand{\nw}{\|w^{(N)}\|_2}
\newcommand{\exkurt}{\operatorname{exkurt}}
\newcommand{\skw}{\operatorname{skew}}

\title[Decoupling activity and weight]{Decoupling activity and weight in weighted-threshold coupon collection: when is the quorum time asymptotically normal?}

\author{Aristides V. Doumas}
\address{Department of Mathematics, School of Applied Mathematical and Physical Sciences, National Technical University of Athens, Zografou Campus, 15780 Athens, Greece; and Archimedes/Athena Research Center, Greece}
\email{adou@math.ntua.gr}

\author{S. Spektor}
\address{School of Data, Computing and Mathematics, Canisius University, 2001 Main Street, Buffalo, NY 14208-1098, USA}
\email{spektors@canisius.edu}

\date{Original version: July 28, 2026. Revised version: December 2026.}

\begin{document}

\begin{abstract}
In the weighted-threshold coupon collector problem of M\"uller and \v{S}ebek, type $i$ is discovered at rate $\lambda p_i$ and contributes weight $w_i$, and the quorum time $\tauN$ is the first time the discovered weight exceeds $\theta$. We decouple activity and weight, $p_i\propto i^{-s}$ and $w_i\propto i^{-r}$, and ask when $\tauN$ has Gaussian fluctuations. With homogeneous clocks ($s=0$) the discovered mass is asymptotically normal if and only if $r\le1/2$. For $r>1/2$ it converges to a Bernoulli series with a smooth density, non-Gaussian for every $\theta$, and the standardised quorum time converges to the negative of this limit, with convergence of moments, for $1/2<r\le1$. The boundary is an $\ell^2$ threshold, not the edge $r=1$ of the diffuse range of the weights. Concentrating activity on the heavy types ($0<s<1$) restores normality of the mass and the quorum time for all $0\le r<1$, giving a central limit theorem for the aligned model; the opposite ordering does not when $1/2<r\le1$. The mechanism is resolution: a heavy type with a fast clock is discovered early and carries no variance. For general profiles, convergence of the $\sigma_N$-standardised mass to $\mathcal N(0,1)$ is equivalent to a Lindeberg condition evaluated with the resolved discovery probabilities; it requires the maximal variance share to vanish, but this alone is not sufficient. Within the Zipf family these conditions coincide on the region we treat, giving a complete classification there. Convergence can be slow: at $s=1/4$, $r=0.9$ the standardised mass moves away from the Gaussian until $N\approx10^6$.
\end{abstract}


\maketitle

\section{Introduction}\label{sec:intro}

Fix $N\in\N$, probability vectors $p^{(N)}$ and $w^{(N)}$, a rate $\lambda>0$ and a threshold $\theta\in(0,1)$. Following \cite{MS}, let $T_i\sim\mathrm{Exp}(\lambda p_i)$, $1\le i\le N$, be independent and set
\begin{equation}\label{eq:model}
M_N(t):=\sum_{i=1}^N w_i\,\mathbf 1\{T_i\le t\},\qquad \tauN:=\inf\{t\ge 0:\ M_N(t)>\theta\}.
\end{equation}
Here $p$ is the \emph{activity profile} and $w$ the \emph{weight profile}. We write $m_N(t):=\E M_N(t)$ and $\sigma_N^2(t):=\Var M_N(t)$; the \emph{mean crossing time} $\tN$ is the unique solution of $m_N(\tN)=\theta$, and we abbreviate $\sigma_N:=\sigma_N(\tN)$, the standard deviation of the discovered mass at that deterministic time. We also write $\wst:=\max_{1\le i\le N}w_i$ and $\nw^2:=\sum_i w_i^2$; $\zeta(a):=\sum_{i\ge1}i^{-a}$ ($a>1$) denotes the Riemann zeta function. Finally, we set
\begin{equation}\label{eq:bq}
b_i:=\lambda p_i\tN,\qquad q_i:=1-e^{-b_i}=\P(T_i\le \tN).
\end{equation}

M\"uller and \v{S}ebek \cite{MS} stress that $p$ and $w$ need not coincide. Their concentration estimates and law of large numbers allow $p\ne w$, and for homogeneous clocks they obtain $\lambda\tauN/N\to-\log(1-\theta)$ for every diffuse weight profile \cite[Theorem 4.1]{MS}. Their detailed analysis of the Zipf family takes $p_i=w_i\propto i^{-s}$; there the weights are diffuse for $0\le s\le1$ and atomic for $s>1$ \cite[Definition 3.1, Remark 3.2]{MS}. These results are first order: $\tauN$ is deterministic on the scale $N$ for $0\le s<1$, has scale $H_N N^{\theta}$ at $s=1$ \cite[Theorem 6.3]{MS}, and is genuinely random for $s>1$. The fluctuation law at $s=1$ is left open there. Extending the model to general pairs is the first open problem of \cite[Section 9]{MS}. We study
\begin{equation}\label{eq:zipf}
p_i=\frac{i^{-s}}{H^{(s)}_N},\qquad w_i=\frac{i^{-r}}{H^{(r)}_N},\qquad H^{(a)}_N:=\sum_{j\le N}j^{-a},
\end{equation}
with $s,r\ge0$ independent; the aligned model is the diagonal $r=s$. The Zipf law is a standard coupon distribution, and Zipf against uniform collection was studied by Doumas and Papanicolaou \cite{DP19}; the point here is that decoupling the rate exponent from the weight exponent produces phenomena absent from both the pure Zipf and the aligned model. Coupon collection has a substantial literature in this journal, including exact computation and approximation of the coupon-collector and negative occupancy distributions \cite{ONeill}, connections with missing-word counts and omnibus sequences together with a survey of limit results \cite{ABSG}, and collection from a mixture of a rare and a frequent coupon family \cite{Doumas25}. The last is closest in spirit to the present work: there, as here, the interaction between coupons of very different frequencies drives the asymptotics. All of these measure collection by the number of coupons, or of complete sets, obtained; the weighted threshold, in which coupons count by a weight unrelated to their frequency, is what is new in \cite{MS} and in the present decoupled setting.

\subsection*{Summary of findings}
\begin{enumerate}[label=(\Alph*),leftmargin=*]
\item \emph{Homogeneous clocks, $s=0$.} The discovered mass $M_N(\tN)$ is asymptotically normal if and only if $r\le1/2$. For $r>1/2$ its normalised limit is the Bernoulli series $X=\sum_ia_i(B_i-\theta)$ (Theorem~\ref{thm:atomic}). This law has a bounded $C^\infty$ density, is not Gaussian for any $\theta$, and has no Gaussian convolution factor (Proposition~\ref{prop:X}). The quorum time inherits the limit $-X$, with convergence of all moments, for $1/2<r\le1$ (Theorem~\ref{thm:tau-s0}, Proposition~\ref{prop:moments}); for $r>1$, $\lambda\tauN/N$ converges to a non-degenerate random hitting time and no affine normalisation of $\tauN$ is asymptotically normal (Proposition~\ref{prop:r>1}). The boundary $r=1/2$ is the $\ell^2$ threshold $\wst/\nw\to0$, not the edge $r=1$ of the diffuse range in the sense of \cite[Definition 3.1]{MS}: the weights are diffuse ($\wst\to0$) throughout $1/2<r\le1$, yet normality fails there.
\item \emph{Activity on the heavy types restores normality.} In \eqref{eq:zipf} the heaviest types are also the fastest. For every $0<s<1$ and $0\le r<1$ both the mass and the quorum time are then asymptotically normal (Theorems~\ref{thm:zipf-mass} and \ref{thm:zipf-tau}). On the diagonal this proves a central limit theorem for the aligned model for $0<s<1$. The ordering matters: if the activity profile is reversed, so that the heaviest types are the slowest, neither the mass nor the quorum time is asymptotically normal for any $0<s<1$ when $1/2<r\le1$ (Proposition~\ref{prop:reversed}).
\item \emph{A slow crossover, not a third phase.} At small $s>0$ simulations show persistent skewness and growing kurtosis. The heaviest type is resolved with probability $1-e^{-b_1}$, where $b_1=-\log(1-\theta)$ when $s=0$ and $b_1\sim(1-s)\alpha_{s,r,\theta}N^s$ when $0<s<1$ and $0\le r<1$ (Proposition~\ref{prop:b1}). The remaining types still fluctuate, and exact computation of the cumulants of the mass shows that at $s=1/4$, $r=0.9$ it moves away from the Gaussian until $N$ of order $10^6$ and only then turns back (Tables~\ref{tab:BE} and \ref{tab:largeN}); the scale depends strongly on $(s,r)$ (Section~\ref{sec:crossover}); the Berry--Esseen bound of Proposition~\ref{prop:BE} is very weak throughout this range.
\item \emph{What the right criterion is.} For the mass at a deterministic time and arbitrary profiles, convergence of the $\sigma_N$-standardised mass $S_N$ to $\mathcal N(0,1)$ is equivalent to the Lindeberg condition, which is equivalent to a resolved-weight truncation condition $T_N(\varepsilon)\to0$ (Theorem~\ref{thm:char}); it requires the maximal variance share $L_N$ to tend to $0$ (Theorem~\ref{thm:nec}), but that alone is not sufficient (Proposition~\ref{prop:ref-example}). The standardisation by $\sigma_N$ matters: under some other normalisation the mass can be asymptotically normal while $L_N\not\to0$ (Remark~\ref{rem:std}). Within the Zipf family, on the region where our results apply, all these conditions coincide (Corollary~\ref{cor:class}).
\end{enumerate}

\subsection*{The mechanism}
In the aligned model the heaviest type is also the fastest. Its indicator resolves to $1$ long before the threshold is approached, so at the crossing time it is essentially deterministic and contributes no variance; concentration of weight is automatically compensated by concentration of activity. Decouple, and the compensation can be switched off: at $s=0$ every type, however heavy, has discovery probability exactly $\theta$ at the crossing time. A weight profile with $\wst/\nw\not\to0$ then leaves finitely many non-negligible Bernoulli$(\theta)$ summands in the limit, and they do not average out. The limit is nevertheless a smooth law: infinitely many small Bernoulli terms survive as well, and they smooth it without making it Gaussian.

\subsection*{Organisation}
Section~\ref{sec:background} recalls the first-order theory of \cite{MS} and collects the tools we use: the mean profile, an inversion lemma that transfers limit laws from the mass to the hitting time, and Riemann-sum asymptotics at the crossing time. Section~\ref{sec:apps} discusses applications. Section~\ref{sec:s0} treats $s=0$; Sections~\ref{sec:phase}--\ref{sec:crossover} describe the effect of $s>0$ and the crossover; Section~\ref{sec:lindeberg} gives the general criterion; Section~\ref{sec:zipf} verifies it for the Zipf family; Section~\ref{sec:class} gives the classification and the separating examples; Section~\ref{sec:discussion} discusses open problems.

\section{Background and tools}\label{sec:background}

Two elementary identities underlie everything. Since the clocks are independent,
\begin{equation}\label{eq:mean-var}
m_N(t)=\sum_{i=1}^N w_i\bigl(1-e^{-\lambda p_it}\bigr),\qquad \sigma^2_N(t)=\sum_{i=1}^N w_i^2e^{-\lambda p_it}\bigl(1-e^{-\lambda p_it}\bigr),
\end{equation}
and since $M_N$ is a non-decreasing right-continuous step function,
\begin{equation}\label{eq:duality}
\{\tauN>t\}=\{M_N(t)\le\theta\}\quad\text{for every }t\ge0.
\end{equation}

\subsection{The first-order theory of \texorpdfstring{\cite{MS}}{[MS]}}
At each fixed $t$, $M_N(t)$ is a weighted sum of independent Bernoulli variables bounded by $\wst$, so Bernstein's inequality gives
\[
\P\bigl(|M_N(t)-m_N(t)|\ge x\bigr)\le2\exp\Bigl(-\frac{x^2}{2\sigma_N^2(t)+\frac23\wst x}\Bigr),
\]
and \eqref{eq:duality} converts this into a two-sided bound on $|\tauN-\tN|$. When the weights are diffuse, i.e.\ $\wst\to0$, one obtains a law of large numbers: if $m_N(a_N\alpha)\to F(\alpha)$ for a continuous strictly increasing $F$, then $\tauN/a_N\to\alpha_\theta$ in probability, where $F(\alpha_\theta)=\theta$. The concentration estimates and law of large numbers of \cite{MS} allow $p\ne w$, and at $s=0$ give the first-order limit for every diffuse weight profile \cite[Theorem 4.1]{MS}. The detailed Zipf analysis there takes $p=w$ and yields the first-order trichotomy described in the Introduction. These results do not identify the fluctuations. Two features of the method matter below: it is a first-order theory (fluctuations are shown to be negligible, not identified), and its organising dichotomy is diffuse versus atomic weights. We shall see that the boundary for asymptotic normality is neither $\wst\to0$ nor determined by $w$ alone.

\subsection{Mean profile}
\begin{lemma}[Mean profile, decoupled case]\label{lem:profile}
Let $0<s<1$, $0\le r<1$, and let $p_i,w_i$ be as in \eqref{eq:zipf}. Then for every $\alpha>0$,
\[
m_N(N\alpha/\lambda)\longrightarrow F_{s,r}(\alpha):=(1-r)\int_0^1x^{-r}\bigl(1-e^{-\alpha(1-s)x^{-s}}\bigr)\,dx .
\]
$F_{s,r}$ is continuous and strictly increasing, $F_{s,r}(0+)=0$ and $F_{s,r}(\infty)=1$. Hence for each $\theta\in(0,1)$ there is a unique $\alpha=\alpha_{s,r,\theta}$ with
\begin{equation}\label{eq:alpha}
F_{s,r}(\alpha_{s,r,\theta})=\theta,
\end{equation}
and $\lambda\tN/N\to\alpha_{s,r,\theta}$.
\end{lemma}

\begin{proof}
For $a<1$, $N^{a-1}H^{(a)}_N\to1/(1-a)$. Hence, with $x_i=i/N$,
\begin{equation}\label{eq:exact}
w_i=(1-r)N^{-1}x_i^{-r}(1+\epsilon_N),\qquad p_i=(1-s)N^{-1}x_i^{-s}(1+\epsilon'_N),
\end{equation}
where $\epsilon_N,\epsilon'_N\to0$ do not depend on $i$. Therefore $m_N(N\alpha/\lambda)=(1-r)(1+\epsilon_N)N^{-1}\sum_i f_N(x_i)$ with $f_N(x)=x^{-r}(1-e^{-\alpha_Nx^{-s}})$ and $\alpha_N=\alpha(1-s)(1+\epsilon'_N)$. Fix $\delta\in(0,1)$. On $[\delta,1]$, $f_N\to f:=x^{-r}(1-e^{-\alpha(1-s)x^{-s}})$ uniformly, and $f$ is continuous, so the Riemann sum over $i>\delta N$ converges to $\int_\delta^1 f$. Since $0\le f_N(x)\le x^{-r}$ and $x^{-r}$ is decreasing, $N^{-1}\sum_{i\le\delta N}f_N(x_i)\le\int_0^\delta x^{-r}dx=\delta^{1-r}/(1-r)$, and the same bound holds for $\int_0^\delta f$. Letting $\delta\downarrow0$ proves the convergence. The integrand is strictly increasing in $\alpha$, continuous, and tends to $0$ and to $x^{-r}$ as $\alpha\to0$ and $\alpha\to\infty$; monotone and dominated convergence give the remaining claims. Finally $m_N$ is increasing in $t$, so $m_N(N\alpha'/\lambda)\to F(\alpha')\gtrless\theta$ for $\alpha'\gtrless\alpha_{s,r,\theta}$ gives $\lambda\tN/N\to\alpha_{s,r,\theta}$.
\end{proof}

\subsection{From the mass to the hitting time}
The following elementary lemma transfers limit laws from the mass to the hitting time.

\begin{lemma}[Inversion]\label{lem:inversion}
Let $h_N>0$ with $h_N/\tN\to0$, and let $Y$ be a random variable with continuous distribution function. Suppose that for every fixed $u\in\R$,
\[
\frac{M_N(\tN+uh_N)-\theta}{\sigma_N}\dto Y+u .
\]
Then $(\tauN-\tN)/h_N\dto -Y$.
\end{lemma}

\begin{proof}
For fixed $u$ and $N$ large, $\tN+uh_N\ge0$, and by \eqref{eq:duality}
$\P\bigl((\tauN-\tN)/h_N>u\bigr)=\P\bigl(M_N(\tN+uh_N)\le\theta\bigr)\to\P(Y+u\le0)=\P(-Y\ge u)$, using continuity of the distribution function of $Y$ at $-u$. Since $-Y$ also has a continuous distribution function, this is convergence in distribution.
\end{proof}

\begin{lemma}[Linearisation]\label{lem:linear}
Let $S_N:=(M_N(\tN)-\theta)/\sigma_N\dto Y$, where $Y$ has a continuous distribution function, put $h_N:=\sigma_N/m_N'(\tN)$, assume $h_N/\tN\to0$, and assume that for every fixed $u$,
\begin{enumerate}[label=(\roman*)]
\item $\bigl(m_N(\tN+uh_N)-\theta\bigr)/\sigma_N\to u$, and
\item $\Var\bigl(M_N(\tN+uh_N)-M_N(\tN)\bigr)/\sigma_N^2\to0$.
\end{enumerate}
Then $m_N'(\tN)\,(\tauN-\tN)/\sigma_N\dto-Y$. Condition (i) holds whenever $h_N^2\sup\{|m_N''(t)|:|t-\tN|\le|u|h_N\}=o(\sigma_N)$, and
\begin{equation}\label{eq:incvar}
\Var\bigl(M_N(t_2)-M_N(t_1)\bigr)\le\sum_i w_i^2\,\lambda p_i(t_2-t_1)e^{-\lambda p_it_1}\qquad(0\le t_1\le t_2).
\end{equation}
\end{lemma}

\begin{proof}
Write $M_N(\tN+uh_N)-\theta=(M_N(\tN)-\theta)+(m_N(\tN+uh_N)-m_N(\tN))+R_N(u)$, where $R_N(u)$ is the centred increment. By (ii), $R_N(u)/\sigma_N\to0$ in $L^2$; by (i) the middle term divided by $\sigma_N$ tends to $u$. Slutsky's theorem gives the hypothesis of Lemma~\ref{lem:inversion}. The sufficient condition for (i) is Taylor's formula, since $m_N(\tN)=\theta$ and $m_N'(\tN)h_N=\sigma_N$. For \eqref{eq:incvar}, the increment is $\sum_iw_i\mathbf 1\{t_1<T_i\le t_2\}$, whose variance is at most $\sum_iw_i^2\P(t_1<T_i\le t_2)=\sum_iw_i^2e^{-\lambda p_it_1}(1-e^{-\lambda p_i(t_2-t_1)})$.
\end{proof}

\subsection{Asymptotics at the crossing time}
For $0<s<1$ and $0\le r<1$ let $\alpha=\alpha_{s,r,\theta}$ be as in \eqref{eq:alpha}, $c:=(1-s)\alpha$, and
\[
g(y):=e^{-y}(1-e^{-y}),\qquad \kappa(y):=g(y)\bigl(e^{-2y}+(1-e^{-y})^2\bigr).
\]
Define the finite constants
\begin{gather*}
J_{s,r}:=\int_0^1x^{-2r}g(cx^{-s})\,dx,\qquad K_{s,r}:=\int_0^1x^{-3r}\kappa(cx^{-s})\,dx,\qquad D_{s,r}:=\int_0^1x^{-r-s}e^{-cx^{-s}}\,dx,\\
G_{s,r}:=\sup_{x\in(0,1]}x^{-2r}g(cx^{-s}).
\end{gather*}
All integrands are bounded on $(0,1]$ and tend to $0$ as $x\downarrow0$, because of the factor $e^{-cx^{-s}}$.

\begin{lemma}[Asymptotics at the crossing time]\label{lem:asym}
Let $0<s<1$, $0\le r<1$, $\theta\in(0,1)$, and let $\xi_i:=\mathbf 1\{T_i\le\tN\}$, $Y_i:=w_i(\xi_i-q_i)$, $v_i:=\Var Y_i=w_i^2q_i(1-q_i)$. Then:
\begin{enumerate}[label=(\alph*)]
\item $b_i=c_Nx_i^{-s}$ for all $i$, with $c_N\to c$; in particular $b_1=c_NN^s\sim(1-s)\alpha_{s,r,\theta}N^s$;
\item $\sigma_N^2\sim(1-r)^2J_{s,r}N^{-1}$;
\item $\max_iv_i\sim(1-r)^2G_{s,r}N^{-2}$;
\item $\sum_i\E|Y_i|^3\sim(1-r)^3K_{s,r}N^{-2}$;
\item $m_N'(\tN)\sim\lambda(1-r)(1-s)D_{s,r}N^{-1}$; moreover, uniformly in $t$ with $|t/\tN-1|\le\eta_N$ for any $\eta_N\to0$, one has $|m_N''(t)|=O(\lambda^2N^{-2})$ and $\sum_iw_i^2\lambda p_ie^{-\lambda p_it}=O(\lambda N^{-2})$.
\end{enumerate}
\end{lemma}

\begin{proof}
By \eqref{eq:exact}, $b_i=\lambda p_i\tN=c_Nx_i^{-s}$ with $c_N=(1-s)(1+\epsilon'_N)\lambda\tN/N\to c$ by Lemma~\ref{lem:profile}; this is (a). For $\beta\ge0$ and a function $\varphi$ with $|\varphi(y)|+|\varphi'(y)|\le Ce^{-y}$ on $[0,\infty)$, put $f_{c'}(x)=x^{-\beta}\varphi(c'x^{-s})$. For $c'$ in $[c/2,2c]$,
\[
\sup_{x\in(0,1]}|f_{c'}(x)-f_c(x)|\le C|c'-c|\sup_{x\in(0,1]}x^{-\beta-s}e^{-(c/2)x^{-s}}=O(|c'-c|),
\]
and $f_c$ extends continuously to $[0,1]$ with $f_c(0)=0$. Hence $N^{-1}\sum_if_{c_N}(x_i)\to\int_0^1f_c$ and $\max_if_{c_N}(x_i)\to\sup_{(0,1]}f_c$. Each quantity in (b)--(e) has this form after inserting \eqref{eq:exact}: $v_i=w_i^2g(b_i)$, $\E|Y_i|^3=w_i^3\kappa(b_i)$, $m_N'(\tN)=\sum_iw_i\lambda p_ie^{-b_i}$, with $(\beta,\varphi)=(2r,g)$, $(3r,\kappa)$, $(r+s,e^{-y})$ respectively, and the prefactors $(1-r)^2N^{-1}$, $(1-r)^3N^{-2}$, $\lambda(1-r)(1-s)N^{-1}$ come from \eqref{eq:exact}. For the uniform statements in (e), $t=\tN(1+\eta)$ replaces $c_N$ by $c_N(1+\eta)\to c$ uniformly in $|\eta|\le\eta_N$; then $|m_N''(t)|=\sum_iw_i(\lambda p_i)^2e^{-\lambda p_it}$ and $\sum_iw_i^2\lambda p_ie^{-\lambda p_it}$ are Riemann sums of the same type with $(\beta,\varphi)=(r+2s,e^{-y})$ and $(2r+s,e^{-y})$ and prefactors $\lambda^2(1-r)(1-s)^2N^{-2}$ and $\lambda(1-r)^2(1-s)N^{-2}$.
\end{proof}

\section{Why decoupling matters in practice}\label{sec:apps}

The aligned assumption $p=w$ is mathematically convenient but empirically special, and the results below show it is not innocuous.

\emph{Weighted quorum and proof-of-stake systems.} Here $w_i$ is stake or voting weight and $p_i$ responsiveness. There is no reason for these to coincide, or even to be ordered the same way: a large stakeholder may run poorly connected infrastructure, and a small one may be highly available. If stake is heavy-tailed ($1/2<r\le1$) while responsiveness is roughly uniform ($s=0$), confirmation times are not asymptotically normal: their standardised limit is $-X$ (Theorem~\ref{thm:tau-s0}), whose excess kurtosis is negative for central thresholds and whose skewness is non-zero for $\theta\ne1/2$, so Gaussian intervals for latency are miscalibrated. What responsiveness heterogeneity does depends on its ordering. If the large stakeholders are also the most responsive ($p_i\propto i^{-s}$, $0<s<1$) and $1/2<r<1$, confirmation times are asymptotically normal (Theorem~\ref{thm:zipf-tau}), but possibly only at very large $N$: at $s=1/4$, $r=0.9$ the exact cumulants in Table~\ref{tab:largeN} show the discovered mass still markedly non-Gaussian at $N=10^7$. The boundary case $r=1$ with $s>0$ is not covered by our results. If instead the large stakeholders are the least responsive, as in the example at the start of this paragraph, then for $1/2<r\le1$ and every $0<s<1$ neither the discovered mass nor the confirmation time is asymptotically normal (Proposition~\ref{prop:reversed}).

\emph{Sampling with unequal inclusion probabilities.} In survey and network sampling, the quantity of interest ($w_i$) and the probability of encountering a unit ($p_i$) are distinct by construction. The threshold time $\tauN$ is the effort required to cover a $\theta$-fraction of the total quantity, and Corollary~\ref{cor:class} identifies, within the Zipf family, when normal-approximation-based stopping rules are asymptotically valid.

\emph{Caching and content delivery.} Object popularity ($p_i$) and object size or value ($w_i$) are not proportional in general. The time for a cache to hold a $\theta$-fraction of the total value is a decoupled quorum time.

The common lesson is an asymmetry: concentration of weight destroys normality, while concentration of activity on the heavy items restores it. A system designer who observes a heavy-tailed weight distribution should ask not only how heavy it is, but whether the heavy items are also the fast ones.

\section{Homogeneous clocks}\label{sec:s0}

Throughout this section $s=0$, so $p_i=1/N$. Then
\begin{equation}\label{eq:s0-mean}
m_N(t)=1-e^{-\lambda t/N},\qquad \tN=-\frac N\lambda\log(1-\theta),\qquad m'_N(\tN)=\frac\lambda N(1-\theta),
\end{equation}
independently of $w$, and at the crossing time every type has discovery probability exactly $\theta$, whence
\begin{equation}\label{eq:s0-var}
\sigma_N^2=\theta(1-\theta)\nw^2,\qquad \nw^2=\frac{H^{(2r)}_N}{\bigl(H^{(r)}_N\bigr)^2}.
\end{equation}
Since $\wst=1/H^{(r)}_N$,
\begin{equation}\label{eq:l2}
\frac{\wst}{\nw}=\frac1{\sqrt{H^{(2r)}_N}}\longrightarrow
\begin{cases}0,& r\le1/2,\\ \zeta(2r)^{-1/2}>0,& r>1/2.\end{cases}
\end{equation}
Moreover $\nw\to0$ if and only if $r\le1$: $\nw^2\asymp N^{-1}$ for $r<1/2$, $\asymp N^{-1}\log N$ for $r=1/2$, $\asymp N^{2r-2}$ for $1/2<r<1$, and $\sim\zeta(2)/\log^2N$ for $r=1$. We use the standardised quorum time
\begin{equation}\label{eq:VN}
V_N:=\frac{1-\theta}{\nw}\Bigl(\frac{\lambda\tauN}{N}+\log(1-\theta)\Bigr)=\frac{m_N'(\tN)}{\nw}\,(\tauN-\tN).
\end{equation}

The first-order statement $\lambda\tauN/N\to-\log(1-\theta)$ holds for every diffuse weight profile by \cite[Theorem 4.1]{MS}. The next two theorems identify the fluctuations around it.

\begin{theorem}[Gaussian phase]\label{thm:gauss-s0}
Let $s=0$, $\theta\in(0,1)$ and $0\le r\le1/2$. Then $(M_N(\tN)-\theta)/\sigma_N\dto\mathcal N(0,1)$ and $V_N\dto\mathcal N(0,\theta(1-\theta))$; equivalently
\begin{equation}\label{eq:gauss-s0}
\frac1{\nw}\Bigl(\frac{\lambda\tauN}N+\log(1-\theta)\Bigr)\dto\mathcal N\Bigl(0,\frac\theta{1-\theta}\Bigr),
\end{equation}
with $\nw\asymp N^{-1/2}$ for $r<1/2$ and $\nw\asymp N^{-1/2}\sqrt{\log N}$ for $r=1/2$. All moments of $V_N$ converge to those of the limit.
\end{theorem}

\begin{proof}
The summands $w_i(\mathbf 1\{T_i\le\tN\}-\theta)$ are independent, centred, bounded by $\wst$, with total variance $\sigma_N^2$. By \eqref{eq:l2}, $\wst/\sigma_N\to0$, so for every $\varepsilon>0$ the Lindeberg truncation set is empty for large $N$, and the Lindeberg--Feller theorem gives the claim for the mass. For the hitting time apply Lemma~\ref{lem:linear} with $Y\sim\mathcal N(0,1)$ and $h_N=\sigma_N/m_N'(\tN)=N\sqrt{\theta(1-\theta)}\,\nw/(\lambda(1-\theta))$, so $h_N/\tN\asymp\nw\to0$. Since $|m_N''|\le(\lambda/N)^2$, we have $h_N^2\sup|m_N''|/\sigma_N=O(\nw)\to0$, which gives (i). By \eqref{eq:incvar} with $p_i=1/N$, the increment over a window of length $|u|h_N$ has variance at most $\nw^2\lambda|u|h_N/N$, and dividing by $\sigma_N^2$ gives $O(\nw)\to0$, which is (ii). Hence $m_N'(\tN)(\tauN-\tN)/\sigma_N\dto\mathcal N(0,1)$, i.e.\ $V_N\dto\mathcal N(0,\theta(1-\theta))$ by \eqref{eq:s0-var}--\eqref{eq:VN}. Convergence of moments is Proposition~\ref{prop:moments}.
\end{proof}

For $r>1/2$ the Lindeberg condition fails by \eqref{eq:l2}, and there is no compensation to rescue it, because at $s=0$ the heavy types are maximally random. We now identify the limit.

\begin{theorem}[Bernoulli-series limit of the discovered mass]\label{thm:atomic}
Let $s=0$, $\theta\in(0,1)$, $r>1/2$. Set
\[
a_i:=\frac{i^{-r}}{\sqrt{\zeta(2r)}},\quad i\ge1,\qquad\text{so that }\sum_{i\ge1}a_i^2=1,
\]
and let $(B_i)_{i\ge1}$ be i.i.d.\ Bernoulli$(\theta)$. Then
\begin{equation}\label{eq:atomic}
\frac{M_N(\tN)-\theta}{\nw}\dto X:=\sum_{i\ge1}a_i(B_i-\theta),
\end{equation}
the series converging almost surely and in $L^2$.
\end{theorem}

\begin{proof}
At the crossing time, $M_N(\tN)=\sum_{i\le N}w_iB^{(N)}_i$ with $B^{(N)}_i:=\mathbf 1\{T_i\le\tN\}$ i.i.d.\ Bernoulli$(\theta)$ by \eqref{eq:s0-mean}. Hence
\[
\frac{M_N(\tN)-\theta}{\nw}=\sum_{i\le N}\frac{w_i}{\nw}\bigl(B^{(N)}_i-\theta\bigr),\qquad \frac{w_i}{\nw}=\frac{i^{-r}}{\sqrt{H^{(2r)}_N}}\longrightarrow a_i\quad(i\text{ fixed}).
\]
The coefficients are uniformly square-summable: $\sum_{i\le N}(w_i/\nw)^2=1$, and for $K<N$, $\sum_{K<i\le N}(w_i/\nw)^2=(H^{(2r)}_N-H^{(2r)}_K)/H^{(2r)}_N\le(\zeta(2r)-H^{(2r)}_K)/H^{(2r)}_K=:\varepsilon_K\to0$. Truncating at a fixed $K$, the head converges in distribution to $\sum_{i\le K}a_i(B_i-\theta)$ (finitely many terms with converging coefficients), while both tails have variance at most $\theta(1-\theta)\varepsilon_K$. A standard approximation argument gives \eqref{eq:atomic}. Almost sure and $L^2$ convergence of the series follow from the Khinchin--Kolmogorov convergence theorem, since the summands are independent, centred, and $\sum a_i^2<\infty$.
\end{proof}

Although $X$ is an infinite sum of discrete variables, it is not a discrete law: it has a smooth density. Atomicity of the \emph{weight profile} and atomicity of the \emph{limit law} must be distinguished. The following proposition records the properties of $X$ we use; part (a) and its proof follow the argument supplied by one of the referees.

\begin{proposition}[Properties of the limit $X$]\label{prop:X}
Let $r>1/2$, $\theta\in(0,1)$, $v:=\theta(1-\theta)$, and let $X$ be as in \eqref{eq:atomic}.
\begin{enumerate}[label=(\alph*)]
\item There are $C_1,t_0>0$ with $|\varphi_X(t)|\le\exp(-C_1|t|^{1/r})$ for $|t|\ge t_0$, where $\varphi_X$ is the characteristic function. Consequently $X$ has a bounded $C^\infty$ density; in particular $\P(X=x)=0$ for every $x$.
\item $X$ has finite exponential moments and $\Var X=v$. Its cumulants of order $n\ge2$ are given by $\kappa_n(X)=\kappa_n(B_1)\sum_{i\ge1}a_i^n$. In particular
\begin{equation}\label{eq:kurt}
\skw(X)=\frac{(1-2\theta)\sum_ia_i^3}{\sqrt{\theta(1-\theta)}},\qquad \exkurt(X)=\frac{1-6\theta(1-\theta)}{\theta(1-\theta)}\sum_{i\ge1}a_i^4 .
\end{equation}
The factors $1-2\theta$ and $1-6\theta(1-\theta)$ have no common zero (the zeros are $\theta=1/2$ and $\theta=(3\pm\sqrt3)/6$ respectively), so $X$ is not Gaussian for any $\theta\in(0,1)$.
\item There is $C_2$ such that for every $T\ge1$ some $t\in[T,2T]$ satisfies $|\varphi_X(t)|\ge\exp(-C_2T^{1/r})$. Consequently $X$ has no non-degenerate Gaussian convolution factor, for any $\theta\in(0,1)$: there are no independent $Z\sim\mathcal N(0,\varsigma^2)$, $\varsigma>0$, and $W$ with $X\overset d=Z+W$.
\end{enumerate}
\end{proposition}

\begin{proof}
Write $a_i=c_0i^{-r}$ with $c_0=\zeta(2r)^{-1/2}$. For a single term, $|\E e^{iya(B-\theta)}|^2=1-4v\sin^2(ya/2)$, so by independence and passage to the limit from partial sums,
\[
|\varphi_X(t)|^2=\prod_{i\ge1}\bigl(1-4v\sin^2(ta_i/2)\bigr).
\]
(a) Let $|t|$ be large and $K:=\lceil(c_0|t|)^{1/r}\rceil$, so that $|ta_i|\le1$ for $i\ge K$. Discard the factors with $i<K$ (each lies in $[0,1]$) and use $1-u\le e^{-u}$ and $|\sin(y/2)|\ge|y|/\pi$ for $|y|\le1$:
\[
|\varphi_X(t)|^2\le\exp\Bigl(-\frac{4v}{\pi^2}t^2c_0^2\sum_{i\ge K}i^{-2r}\Bigr)\le\exp\Bigl(-\frac{4vc_0^2}{\pi^2}\,\frac{t^2K^{1-2r}}{2r-1}\Bigr).
\]
Since $K\le2(c_0|t|)^{1/r}$ for large $|t|$ and $1-2r<0$, $t^2K^{1-2r}\ge C|t|^{2+(1-2r)/r}=C|t|^{1/r}$. Hence $|t|^m\varphi_X(t)$ is integrable for every $m\ge0$, Fourier inversion gives a bounded continuous density $f_X(x)=(2\pi)^{-1}\int e^{-itx}\varphi_X(t)\,dt$, and differentiation under the integral sign gives $f_X\in C^\infty$.

(b) By Hoeffding's inequality \cite{Hoeffding}, each partial sum $X_n=\sum_{i\le n}a_i(B_i-\theta)$ satisfies $\E e^{zX_n}\le e^{z^2/8}$ for real $z$, uniformly in $n$; by Fatou's lemma the same bound holds for $X$, and $\E e^{zX_n}\to\E e^{zX}$ by uniform integrability. The same uniform integrability holds for complex $z$, since $|e^{zX_n}|=e^{(\mathrm{Re}\,z)X_n}$, so $\E e^{zX}=\prod_i\E e^{za_i(B_1-\theta)}$ for all complex $z$. For $|z|\le\rho$ with $\rho$ small, each factor satisfies $|\E e^{za_i(B_1-\theta)}-1|\le Ca_i^2|z|^2\le\frac12$ (the first-order term vanishes because $B_1-\theta$ is centred), so its principal logarithm is analytic and $O(a_i^2|z|^2)$ uniformly on $\{|z|\le\rho\}$. Hence $\log\E e^{zX}=\sum_i\log\E e^{za_i(B_1-\theta)}$ converges uniformly on this complex disc, and by Weierstrass' theorem it can be differentiated termwise at $0$. This gives the cumulant formula, and \eqref{eq:kurt} follows from $\kappa_2(B_1)=v$, $\kappa_3(B_1)=v(1-2\theta)$, $\kappa_4(B_1)=v(1-6v)$. All $a_i>0$, so $\sum a_i^3>0$ and $\sum a_i^4>0$. A Gaussian law has vanishing cumulants of order $\ge3$; since $\kappa_3(X)$ and $\kappa_4(X)$ never vanish simultaneously, $X$ is not Gaussian.

(c) Since $4v\le1$, each factor satisfies $1-4v\sin^2(ta_i/2)\ge\cos^2(ta_i/2)$, so $-\log|\varphi_X(t)|\le\sum_i-\log|\cos(ta_i/2)|$. Average over $t\in[T,2T]$; by Tonelli's theorem the average of the sum is the sum of the averages. If $a_iT\ge1$, the substitution $u=ta_i/2$ turns the average of $-\log|\cos(ta_i/2)|$ into the average of $-\log|\cos u|$ over an interval of length $L=Ta_i/2\ge1/2$. Since $\int_0^\pi-\log|\cos u|\,du=\pi\log2$, that average is at most $(1+\pi/L)\log2\le(1+2\pi)\log2$. There are at most $(c_0T)^{1/r}$ such indices. If $a_iT<1$, then $|ta_i/2|<1$ on $[T,2T]$, and $-\log\cos x\le x^2$ for $|x|\le1$ gives a contribution at most $T^2a_i^2$; summing over these indices gives at most $T^2\sum_{i>(c_0T)^{1/r}}a_i^2\le CT^{1/r}$. Hence $T^{-1}\int_T^{2T}-\log|\varphi_X(t)|\,dt\le C_2T^{1/r}$, and some $t\in[T,2T]$ satisfies $|\varphi_X(t)|\ge\exp(-C_2T^{1/r})$. If $X\overset d=Z+W$ as in the statement, then $|\varphi_X(t)|\le e^{-\varsigma^2t^2/2}\le e^{-\varsigma^2T^2/2}$ on $[T,2T]$, which contradicts this for large $T$ because $1/r<2$.
\end{proof}

\begin{remark}
For $\theta\ne1/2$ every factor is at least $(1-2\theta)^2>0$, and splitting the product at $i\approx(c_0|t|)^{1/r}$ as in (a) gives the lower bound $|\varphi_X(t)|\ge\exp(-C|t|^{1/r})$ for every $|t|\ge1$. At $\theta=1/2$ the factors are $\cos^2(ta_i/2)$, which vanish on a discrete set of $t$, so no pointwise bound of this kind holds; this is why (c) is stated for some $t$ in each interval $[T,2T]$, which suffices to exclude a Gaussian factor.
\end{remark}

\begin{theorem}[Non-normality of the quorum time, $1/2<r\le1$]\label{thm:tau-s0}
Let $s=0$, $\theta\in(0,1)$ and $1/2<r\le1$. Then
\[
V_N=\frac{m_N'(\tN)}{\nw}(\tauN-\tN)\dto -X,
\]
and all moments of $V_N$ converge to those of $-X$. In particular the skewness and excess kurtosis of $\tauN$ converge to $-\skw(X)$ and $\exkurt(X)$ in \eqref{eq:kurt}; the limiting excess kurtosis is strictly negative for $(3-\sqrt3)/6<\theta<(3+\sqrt3)/6$. No affine normalisation of $\tauN$ converges to a non-degenerate Gaussian law.
\end{theorem}

\begin{proof}
By Theorem~\ref{thm:atomic} and \eqref{eq:s0-var}, $S_N=(M_N(\tN)-\theta)/\sigma_N\dto Y:=X/\sqrt{\theta(1-\theta)}$, which has a continuous distribution function by Proposition~\ref{prop:X}(a). The verification of (i) and (ii) in Lemma~\ref{lem:linear} is word for word that in the proof of Theorem~\ref{thm:gauss-s0}, and uses only $\nw\to0$, which holds for $r\le1$. Hence $m_N'(\tN)(\tauN-\tN)/\sigma_N\dto-Y$, i.e.\ $V_N\dto-X$. Moment convergence is Proposition~\ref{prop:moments}. If $(\tauN-a_N)/b_N$ converged to a non-degenerate Gaussian law for some $a_N\in\R$, $b_N>0$, then, since $V_N$ is an affine function of $\tauN$ converging to the non-degenerate law of $-X$, the convergence of types theorem \cite[Theorem 14.2]{Billingsley} would make $-X$ Gaussian, contradicting Proposition~\ref{prop:X}(b).
\end{proof}

\begin{proposition}[Uniform moment bounds]\label{prop:moments}
Let $s=0$, $\theta\in(0,1)$ and $0\le r\le1$. Then $\sup_N\E|V_N|^p<\infty$ for every $p\ge1$. Consequently, along any subsequence on which $V_N$ converges in distribution, all its moments converge.
\end{proposition}

\begin{proof}
Write $\omega=\nw$, $\bar\theta=1-\theta$ and $t_u:=\tN+N\omega u/(\lambda\bar\theta)$, so that $\{V_N>u\}=\{\tauN>t_u\}$. By \eqref{eq:s0-mean}, $m_N(t_u)-\theta=\bar\theta(1-e^{-\omega u/\bar\theta})$.

\emph{Upper tail.} Let $u>0$. By \eqref{eq:duality} and Hoeffding's inequality \cite{Hoeffding} (the summands of $M_N(t)$ take values in $[0,w_i]$),
\[
\P(V_N>u)=\P\bigl(M_N(t_u)\le\theta\bigr)\le\exp\bigl(-2\bar\theta^2(1-e^{-\omega u/\bar\theta})^2/\omega^2\bigr).
\]
For $\omega u\le\bar\theta$, $1-e^{-y}\ge(1-e^{-1})y$ on $[0,1]$ gives the bound $\exp(-2(1-e^{-1})^2u^2)$. For $\omega u>\bar\theta$ the bound is $\eta_N:=\exp(-2(1-e^{-1})^2\bar\theta^2/\omega^2)$. In addition $\{M_N(t)\le\theta\}$ requires some type to be undiscovered, so $\P(V_N>u)\le Ne^{-\lambda t_u/N}=N\bar\theta e^{-\omega u/\bar\theta}$. Put $u_0:=\bar\theta/\omega$. With $u=\bar\theta y/\omega$ and $y_N:=\log(N\bar\theta/\eta_N)$,
\[
\int_{u_0}^\infty pu^{p-1}\P(V_N>u)\,du\le\Bigl(\frac{\bar\theta}\omega\Bigr)^p\Bigl[\eta_N y_N^p+\int_{y_N}^\infty py^{p-1}N\bar\theta e^{-y}dy\Bigr]\le C_p\,\omega^{-p}\eta_N(1+y_N)^p.
\]
For $0\le r\le1$ we have $\omega\to0$ and $\omega^2\log N\to0$, so $y_N=O(\omega^{-2})$ and the right-hand side is $O(\omega^{-3p}e^{-c/\omega^2})\to0$.

\emph{Lower tail.} Let $u>0$. If $t_{-u}<0$ then $\P(V_N<-u)=0$. Otherwise $\{\tauN<t_{-u}\}\subseteq\{M_N(t_{-u})>\theta\}$, and $\theta-m_N(t_{-u})=\bar\theta(e^{\omega u/\bar\theta}-1)\ge\omega u$, so Hoeffding's inequality gives $\P(V_N<-u)\le e^{-2u^2}$.

Combining, $\E|V_N|^p=\int_0^\infty pu^{p-1}\P(|V_N|>u)\,du$ is bounded uniformly in $N$. Uniform boundedness of all moments implies uniform integrability of every power, hence moment convergence along any subsequence that converges in distribution.
\end{proof}

\begin{proposition}[The regime $r>1$]\label{prop:r>1}
Let $s=0$, $\theta\in(0,1)$, $r>1$, $q^{(r)}_i:=i^{-r}/\zeta(r)$, let $(E_i)_{i\ge1}$ be i.i.d.\ Exp$(1)$, and set
\[
\mathcal G(x):=\sum_{i\ge1}q^{(r)}_i\mathbf 1\{E_i\le x\},\qquad \mathcal Y:=\inf\{x\ge0:\mathcal G(x)>\theta\}.
\]
Then $\lambda\tauN/N\dto\mathcal Y$. The variable $\mathcal Y$ is almost surely finite and positive and is not almost surely constant. Consequently no affine normalisation of $\tauN$ converges to a non-degenerate Gaussian law.
\end{proposition}

\begin{proof}
Couple the clocks as $T_i=(N/\lambda)E_i$. Then $\lambda\tauN/N=\inf\{x:\mathcal G_N(x)>\theta\}$ with $\mathcal G_N(x)=\sum_{i\le N}w_i\mathbf 1\{E_i\le x\}$. Since $w_i=i^{-r}/H^{(r)}_N\to q^{(r)}_i$ for each $i$ and both are probability vectors, Scheff\'e's lemma gives $\sum_i|w_i-q^{(r)}_i|\to0$ (with $w_i:=0$ for $i>N$), and since $\sup_x|\mathcal G_N(x)-\mathcal G(x)|\le\sum_i|w_i-q^{(r)}_i|$ deterministically, $\sup_x|\mathcal G_N(x)-\mathcal G(x)|\to0$ for every realisation.

Almost surely: $\mathcal G(x)\to1>\theta$ as $x\to\infty$ and $\mathcal G(x)\to0<\theta$ as $x\downarrow0$, so $\mathcal Y\in(0,\infty)$; and $\mathcal G$ is strictly increasing, because every interval with rational endpoints contains infinitely many $E_i$ by the second Borel--Cantelli lemma. Fix $\delta>0$. Then $\mathcal G(\mathcal Y-\delta)<\theta<\mathcal G(\mathcal Y+\delta)$, the first by strict monotonicity, the second because the infimum provides some $x<\mathcal Y+\delta$ with $\mathcal G(x)>\theta$, and $\mathcal G$ is increasing. Once $\sup_x|\mathcal G_N-\mathcal G|$ is smaller than both gaps, monotonicity of $\mathcal G_N$ forces $\lambda\tauN/N\in[\mathcal Y-\delta,\mathcal Y+\delta]$. Hence $\lambda\tauN/N\to\mathcal Y$ almost surely under the coupling, and in distribution in general.

Suppose $\mathcal Y=y_0$ almost surely. Then $\mathcal G(y_0-)\le\theta\le\mathcal G(y_0)$, and almost surely no $E_i$ equals $y_0$, so $\mathcal G(y_0-)=\mathcal G(y_0)$ and therefore $\mathcal G(y_0)=\theta$ almost surely. But $\Var\mathcal G(y_0)=\sum_i(q^{(r)}_i)^2e^{-y_0}(1-e^{-y_0})>0$, a contradiction. The final claim follows from the convergence of types theorem \cite[Theorem 14.2]{Billingsley}, since a Gaussian law is not supported in $[0,\infty)$.
\end{proof}

\begin{remark}[The case $r=2$]\label{rem:r2}
The restriction $r\le1$ in Theorem~\ref{thm:tau-s0} is necessary for every $r>1$. For $r>1$, $\nw$ tends to $\sqrt{\zeta(2r)}/\zeta(r)>0$, so by Proposition~\ref{prop:r>1} $V_N$ converges to an affine image of $\mathcal Y$ with positive slope; $\mathcal Y$ is unbounded above (with positive probability the finitely many heaviest types, which carry weight more than $1-\theta$, are all still undiscovered at any given time), whereas $X$ is bounded because $\sum_ia_i<\infty$. In particular the limiting excess kurtosis need not be negative for central $\theta$, as the following example (pointed out by both referees) shows. Take $s=0$, $r=2$ and $\theta=1/2$. Then $w_1=1/H^{(2)}_N>6/\pi^2>1/2$ and $\sum_{i\ge2}w_i<1/2$, so the threshold is crossed exactly when type $1$ is found: $\tauN=T_1$, so $\lambda\tauN/N$ has exactly the $\mathrm{Exp}(1)$ law, with excess kurtosis $6$. This is consistent with Proposition~\ref{prop:r>1}: here $q^{(2)}_1>\theta$ and $\mathcal Y=E_1$. Note that the mass limit, Theorem~\ref{thm:atomic}, remains valid for $r>1$; what fails is the linearisation, because $\nw\not\to0$.
\end{remark}

\begin{remark}[Skewness as a diagnostic]\label{rem:skew}
At $\theta=1/2$ the limit $X$ is symmetric, so the leading non-Gaussian signature of the limit is in the fourth cumulant, and a test based on skewness alone would wrongly suggest normality in the limit. For $\theta\ne1/2$, $\skw(X)\ne0$ by \eqref{eq:kurt}, and skewness is a valid diagnostic. The residual skewness of $\tauN$ seen at finite $N$ in Table~\ref{tab:sim} ($0.181$, $0.111$, $0.078$ at $(s,r)=(0,0.75)$ and $N=2000$, $8000$, $32000$) comes from the non-linearity of the inversion and vanishes in the limit by Theorem~\ref{thm:tau-s0}. The error terms in the proof are at most of order $\nw^{1/2}$ ($0.18$ at $N=3.2\times10^4$), but this is only an upper bound: the observed skewness decays roughly like $\nw$ itself, the ratio of skewness to $\nw$ being $2.6$, $2.4$ and $2.4$ at the three values of $N$ ($\nw=0.069$, $0.047$, $0.032$).
\end{remark}

\section{Activity on the heavy types restores normality}\label{sec:phase}

\begin{figure}[ht]
\centering
\includegraphics[width=0.95\textwidth]{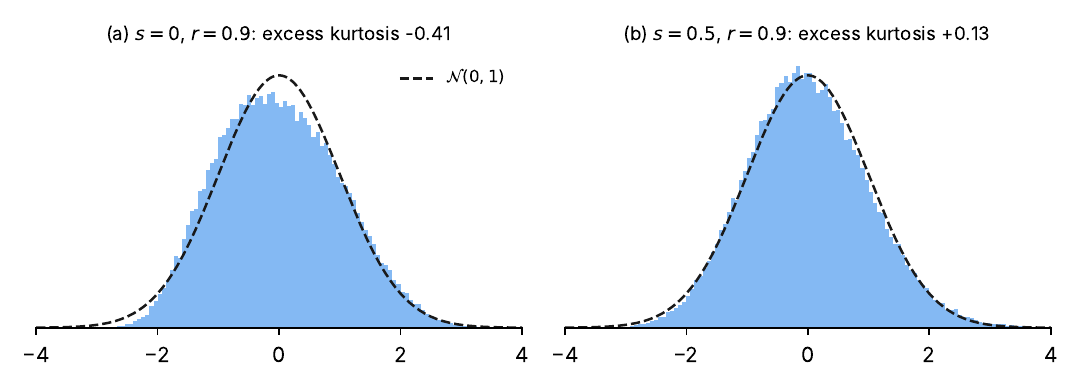}
\caption{Standardised quorum time at $\theta=1/2$, $N=1.6\times10^4$, $10^5$ replications per panel (histograms; dashed: $\mathcal N(0,1)$; panel titles give the sample excess kurtosis, Monte Carlo standard error about $0.02$). (a) Homogeneous clocks ($s=0$) with heavy weights ($r=0.9$): the limit is the non-Gaussian law of $-X$ (Theorem~\ref{thm:tau-s0}), which is smooth, symmetric and platykurtic with excess kurtosis $-0.630$. The empirical value $-0.41$ is still far from this limit, because convergence is slow: the error terms in the proof are at most of order $\nw^{1/2}\approx0.28$ here, and $\nw$ decays only like $N^{-(1-r)}$ up to slowly varying factors. (b) The same weight profile with activity concentration ($s=0.5$): the heavy types are resolved before the threshold and the Gaussian limit applies (Theorem~\ref{thm:zipf-tau}).}
\label{fig:hist}
\end{figure}

\begin{figure}[ht]
\centering
\includegraphics[width=0.66\textwidth]{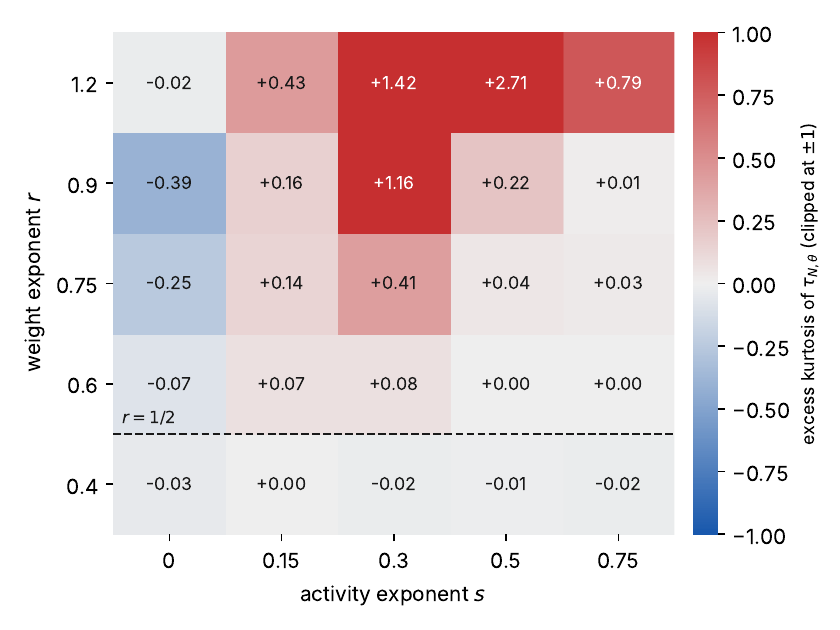}
\caption{Excess kurtosis of $\tauN$ across the $(s,r)$ plane ($N=8000$, $\theta=1/2$, simulated with $10^5$ replications per cell; blue: negative, red: positive). Monte Carlo standard errors are at most $0.04$ in every cell with $r<1$ and at most $0.09$ elsewhere. At $s=0$ the transition occurs at $r=1/2$; for $0<s<1$ and $r<1$ the limit is Gaussian (Theorem~\ref{thm:zipf-tau}), and the large positive values at small $s>0$ and large $r$ are the slow crossover of Section~\ref{sec:crossover}. The edge $r=1$ of the diffuse range of the weights \cite{MS} is not where normality is lost. Cells with $r\ge1$ and $s>0$ lie outside the region treated in this paper. A value near $0$ does not by itself indicate a Gaussian limit: at $(s,r)=(0,1.2)$ the excess kurtosis is $-0.02$, but the limit is non-Gaussian (Proposition~\ref{prop:r>1}) and the skewness is $0.60$. The figure and Table~\ref{tab:sim} come from separate runs; where they overlap ($N=8000$) they agree within Monte Carlo error.}
\label{fig:heat}
\end{figure}

We now allow $s>0$. A heavy type with a fast clock is discovered early, so at the crossing time its indicator is close to $1$ and its Bernoulli variance $e^{-b_i}(1-e^{-b_i})$ is small. This removes the offending summand: concentration of activity on the heavy types is a stabilising force (activity concentrated elsewhere is not; see Proposition~\ref{prop:reversed}). Table~\ref{tab:sim} and Figures~\ref{fig:hist}--\ref{fig:heat} show this numerically. At $r=0.75$, where $s=0$ gives a negative excess kurtosis, taking $s=0.5$ returns it to approximately $0$.

\begin{table}[ht]
\centering
\begin{tabular}{llccc}
\toprule
$(s,r)$ & & $N=2000$ & $N=8000$ & $N=32000$\\
\midrule
$(0,0.75)$ & skew & $0.181$ & $0.111$ & $0.078$\\
 & exkurt & $-0.184$ & $-0.240$ & $-0.283$\\
$(0.25,0.75)$ & skew & $0.442$ & $0.473$ & $0.438$\\
 & exkurt & $0.311$ & $0.518$ & $0.574$\\
$(0.25,0.9)$ & skew & $0.679$ & $0.754$ & $0.864$\\
 & exkurt & $0.587$ & $0.815$ & $1.303$\\
$(0.5,0.75)$ & skew & $0.178$ & $0.105$ & $0.048$\\
 & exkurt & $0.047$ & $0.000$ & $-0.012$\\
\bottomrule
\end{tabular}
\caption{Skewness and excess kurtosis of $\tauN$, $\theta=1/2$, $10^5$ replications per cell (Monte Carlo standard errors at most $0.010$ for skewness and $0.039$ for excess kurtosis). $(0,0.75)$: the limit is $-X$ with skewness $0$ and excess kurtosis $-0.352$ (Theorem~\ref{thm:tau-s0}); the finite-$N$ values approach it slowly (Remark~\ref{rem:skew}). $(0.25,\cdot)$: persistent skewness and growing kurtosis, explained in Section~\ref{sec:crossover} as a slow crossover. $(0.5,0.75)$: both statistics are already close to $0$, consistent with the Gaussian limit of Theorem~\ref{thm:zipf-tau} (convergence of moments is not proved for $s>0$). The row $(0.25,0.9)$ comes from the same runs as Table~\ref{tab:BE}.}
\label{tab:sim}
\end{table}

\begin{table}[ht]
\centering
\begin{tabular}{lccc}
\toprule
$r$ & limit \eqref{eq:kurt} & $N=4000$ & $N=32000$\\
\midrule
$0.75$ & $-0.3523$ & $-0.3610$ & $-0.3553$\\
$0.90$ & $-0.6300$ & $-0.6311$ & $-0.6302$\\
$1.20$ & $-1.0902$ & $-1.0902$ & $-1.0902$\\
\bottomrule
\end{tabular}
\caption{Excess kurtosis of $(M_N(\tN)-\theta)/\nw$ at $s=0$, $\theta=1/2$: the limit \eqref{eq:kurt} and the exact finite-$N$ value $-2\sum_iw_i^4/(\sum_iw_i^2)^2$, which follows from additivity of cumulants. At $\theta=1/2$, $1-6\theta(1-\theta)=-1/2$, so the limit is $-2\sum_ia_i^4=-2\zeta(4r)/\zeta(2r)^2$.}
\label{tab:kurt}
\end{table}

One might conjecture that the central limit theorem holds if and only if the Lindeberg ratio $\wst/\sigma_N\to0$. The ``if'' direction is true for the mass at any deterministic time: when $\wst/\sigma_N\to0$ the Lindeberg truncation set is eventually empty (this is how Theorem~\ref{thm:gauss-s0} was proved). The ``only if'' direction is false. At $s=0.5$, $r=0.75$ the ratio diverges ($2.41,\ 3.94,\ 6.67,\ 11.54$ at $N=10^3,\dots,10^6$), yet the quorum time is asymptotically normal (Theorem~\ref{thm:zipf-tau}). For $s>0$ the ratio grows not because the heaviest weight grows but because $\sigma_N$ is small relative to it: the heavy types have been resolved and so removed from the variance. A first quantitative version of this is the variance share of the heaviest type.

\begin{theorem}[Variance share of the heaviest type]\label{thm:pi}
Let
\begin{equation}\label{eq:pi}
\pi_N:=\frac{w_1^2e^{-b_1}(1-e^{-b_1})}{\sigma^2_N}.
\end{equation}
\begin{enumerate}[label=(\roman*)]
\item If $s=0$ and $r>1/2$, then $\pi_N\to1/\zeta(2r)>0$.
\item If $0<s<1$ and $0\le r<1$, then $\pi_N\to0$; indeed $\pi_N=O(Ne^{-c_NN^s})$ with $c_N\to(1-s)\alpha_{s,r,\theta}$.
\end{enumerate}
\end{theorem}

\begin{proof}
(i) At $s=0$ every $b_i=-\log(1-\theta)$, so $\pi_N=w_1^2/\nw^2=1/H^{(2r)}_N\to1/\zeta(2r)$ by \eqref{eq:l2}. (ii) By Lemma~\ref{lem:asym}(a),(b), $b_1=c_NN^s$ and $\sigma_N^2\asymp N^{-1}$, while $w_1\le1$; hence $\pi_N\le w_1^2e^{-b_1}/\sigma_N^2=O(Ne^{-c_NN^s})$.
\end{proof}

\begin{table}[ht]
\centering
\begin{tabular}{llcccc}
\toprule
$s$ & $r$ & $N=10^3$ & $N=10^4$ & $N=10^5$ & $N=10^6$\\
\midrule
$0$ & $0.75$ & $0.3923$ & $0.3857$ & $0.3837$ & $0.3831$\\
$0$ & $0.90$ & $0.5327$ & $0.5315$ & $0.5313$ & $0.5313$\\
$0.10$ & $0.75$ & $0.3771$ & $0.3575$ & $0.3381$ & $0.3154$\\
$0.25$ & $0.75$ & $0.2790$ & $0.1642$ & $0.0507$ & $0.0036$\\
$0.50$ & $0.75$ & $0.0199$ & $0.0000$ & $0.0000$ & $0.0000$\\
\bottomrule
\end{tabular}
\caption{Variance share $\pi_N$ of the heaviest type, $\theta=1/2$ (exact evaluation). At $s=0$ it converges to $1/\zeta(2r)$ ($0.3828$ at $r=0.75$, $0.5313$ at $r=0.9$); for $s>0$ it vanishes at the rate $e^{-c_NN^s}$ of Theorem~\ref{thm:pi}.}
\label{tab:pi}
\end{table}

The ordering in \eqref{eq:zipf}, under which the heaviest types are also the fastest, is essential for this mechanism. If the activity profile is reversed, the heavy types are not resolved, and normality fails even though the activity exponent is positive.

\begin{proposition}[Reversed activity]\label{prop:reversed}
Let $0<s<1$, $1/2<r\le1$ and $\theta\in(0,1)$, and replace the activity profile in \eqref{eq:zipf} by $p_i=(N+1-i)^{-s}/H^{(s)}_N$, keeping $w_i=i^{-r}/H^{(r)}_N$. For $r<1$ let $\alpha'$ be the unique solution of
\[
(1-r)\int_0^1x^{-r}\bigl(1-e^{-\alpha'(1-s)(1-x)^{-s}}\bigr)\,dx=\theta,
\]
and for $r=1$ let $\alpha':=-\log(1-\theta)/(1-s)$; put $q:=1-e^{-(1-s)\alpha'}\in(0,1)$ (so $q=\theta$ when $r=1$). Let $a_i$ be as in Theorem~\ref{thm:atomic}, $(B_i)$ i.i.d.\ Bernoulli$(q)$, and $Y:=\sum_{i\ge1}a_i(B_i-q)/\sqrt{q(1-q)}$. Then:
\begin{enumerate}[label=(\alph*)]
\item $(M_N(\tN)-\theta)/\nw\dto\sum_{i\ge1}a_i(B_i-q)$, and $S_N\dto Y$; the limit is not Gaussian and has no Gaussian convolution factor (Proposition~\ref{prop:X} with $\theta$ replaced by $q$);
\item $L_N\to1/\zeta(2r)$;
\item $m_N'(\tN)(\tauN-\tN)/\sigma_N\dto-Y$, so no affine normalisation of $\tauN$ converges to a non-degenerate Gaussian law.
\end{enumerate}
\end{proposition}

\begin{proof}
\emph{Crossing time.} Now $p_i=(1-s)N^{-1}(1-x_i+N^{-1})^{-s}(1+\epsilon'_N)$. For $r<1$ the argument of Lemma~\ref{lem:profile} gives $m_N(N\alpha/\lambda)\to(1-r)\int_0^1x^{-r}(1-e^{-\alpha(1-s)(1-x)^{-s}})\,dx$, which is continuous and strictly increasing in $\alpha$. For $r=1$, fix $\delta\in(0,1)$: the indices $i\le\delta N$ carry weight $H_{\delta N}/H_N\to1$, and for them $(1-s)/N\le p_i(1+o(1))\le(1-s)(1-\delta)^{-s}/N$, so every limit point of $m_N(N\alpha/\lambda)$ lies between $1-e^{-\alpha(1-s)}$ and $1-e^{-\alpha(1-s)(1-\delta)^{-s}}$; letting $\delta\downarrow0$, $m_N(N\alpha/\lambda)\to1-e^{-\alpha(1-s)}$. In both cases $\lambda\tN/N\to\alpha'$, and for each fixed $i$, $b_i=\lambda p_i\tN\to(1-s)\alpha'$ and $q_i\to q$.

(a) The proof of Theorem~\ref{thm:atomic} applies verbatim, with the Bernoulli$(\theta)$ indicators replaced by independent Bernoulli$(q_i)$ indicators: the normalised coefficients $w_i/\nw$ converge to $a_i$ and are uniformly square-summable, the head $i\le K$ converges to $\sum_{i\le K}a_i(B_i-q)$ because $q_i\to q$, and the tails have variance at most $\frac14\varepsilon_K$. The same uniform square-summability gives $\sigma_N^2/\nw^2\to q(1-q)$, hence $S_N\dto Y$. Proposition~\ref{prop:X} uses only that the Bernoulli parameter lies in $(0,1)$.

(b) We have $v_1/\nw^2\to a_1^2q(1-q)$, so it suffices to show that $v_1$ is eventually the largest $v_i$. Fix $\delta>0$. For $2\le i\le\delta N$, $b_i$ lies between $b_1$ and $b_1(1-\delta)^{-s}(1+o(1))$, so $q_i(1-q_i)\le q(1-q)+o_\delta(1)+o(1)$, where $o_\delta(1)\to0$ as $\delta\downarrow0$; since also $w_i\le w_2=2^{-r}w_1$, $v_i/v_1\le2^{-2r}(1+o_\delta(1)+o(1))<1$ for $\delta$ small and $N$ large. For $i>\delta N$, $v_i/\nw^2\le\frac14(\delta N)^{-2r}/H^{(2r)}_N\to0$. Hence $L_N=v_1/\sigma_N^2\to a_1^2=1/\zeta(2r)$.

(c) We verify the conditions of Lemma~\ref{lem:linear}. Throughout, $t$ ranges over a window $|t-\tN|\le|u|h_N$, on which $t\asymp N/\lambda$ once we know $h_N/\tN\to0$. Since $xe^{-x}\le1/e$ and $x^2e^{-x}\le4/e^2$, for every $i$
\[
\lambda p_ie^{-\lambda p_it}\le\frac1{et},\qquad(\lambda p_i)^2e^{-\lambda p_it}\le\frac4{e^2t^2}.
\]
Hence $|m_N''(t)|\le4/(e^2t^2)=O(\lambda^2N^{-2})$, and by \eqref{eq:incvar} the increment over a window of length $h$ has variance at most $h\nw^2/(et_1)=O(h\lambda\nw^2/N)$. For $i\le N/2$ one has $c/N\le p_i\le C/N$, so $\lambda p_i\tN$ is bounded and these indices, which carry weight at least $1/2$, give $m_N'(\tN)\ge\kappa\lambda/N$ for some $\kappa>0$. Since $\sigma_N\asymp\nw$ by (a), $h_N=\sigma_N/m_N'(\tN)=O(\nw N/\lambda)$, so $h_N/\tN=O(\nw)\to0$ (here $r\le1$ is used). Then $h_N^2\sup|m_N''|/\sigma_N=O(\nw)\to0$, which is (i), and the increment variance divided by $\sigma_N^2$ is $O(\nw)\to0$, which is (ii). As $Y$ has a continuous distribution function (Proposition~\ref{prop:X}(a)), Lemma~\ref{lem:linear} gives $m_N'(\tN)(\tauN-\tN)/\sigma_N\dto-Y$, and the last claim follows from the convergence of types theorem \cite[Theorem 14.2]{Billingsley}.
\end{proof}

Exact evaluation confirms this. At $(s,r)=(0.5,0.75)$, $\theta=1/2$, one has $q=0.4416$, and the exact skewness of $S_N$ equals $0.0899$, $0.0858$, $0.0837$, $0.0826$ at $N=10^4,\dots,10^7$, approaching the limiting value $(1-2q)\sum_ia_i^3/\sqrt{q(1-q)}=0.0813$, while its excess kurtosis ($-0.342$ at $N=10^7$) matches the limit $-0.3425$. At $(s,r)=(0.5,1)$ the convergence of $q_1$ to $q=\theta$ is only logarithmic ($q_1=0.472$, $0.481$, $0.483$ at $N=10^4$, $10^6$, $10^7$), while $L_N=0.608$ already agrees with $6/\pi^2$. For $0\le r\le1/2$ the reversed model is asymptotically normal: the indices $i\le N/2$ have $q_i$ bounded away from $0$ and $1$, so $\sigma_N\asymp\nw$ and $\wst/\sigma_N\to0$, and the argument of part (c) then gives a Gaussian limit for the quorum time as well.

The heaviest type is, however, not the relevant one once $s>0$; Section~\ref{sec:lindeberg} replaces $\pi_N$ by the maximal share over all types.

\section{The apparent second phase is a crossover}\label{sec:crossover}

Simulations at small $s>0$ at first suggest a second non-Gaussian phase, qualitatively unlike that of Section~\ref{sec:s0}: the skewness stays positive and the excess kurtosis is positive and growing in $N$ (Table~\ref{tab:sim}, rows $s=0.25$). This is not a phase but a slow crossover, and we now quantify it. The relevant quantity is the discovery parameter $b_1=\lambda p_1\tN$ of the heaviest type, which decides whether that type is resolved (discovered with probability $1-e^{-b_1}\approx1$) or still random.

\begin{proposition}[Resolution of the heaviest type]\label{prop:b1}
Let $\theta\in(0,1)$.
\begin{enumerate}[label=(\roman*)]
\item If $s=0$ then $b_1=-\log(1-\theta)$ for every $N$: the heaviest type is never resolved.
\item If $0<s<1$ and $0\le r<1$ then $b_1\sim(1-s)\alpha_{s,r,\theta}N^s$, with $\alpha_{s,r,\theta}$ from \eqref{eq:alpha}; the probability that type $1$ is still undiscovered at $\tN$ is $e^{-b_1}=\exp(-(1+o(1))(1-s)\alpha_{s,r,\theta}N^s)$.
\end{enumerate}
In particular the growth exponent of $b_1$ is exactly $s$; the weight exponent $r$ enters only through the constant.
\end{proposition}

\begin{proof}
(i) is \eqref{eq:s0-mean}: $b_1=\lambda N^{-1}\tN=-\log(1-\theta)$. (ii) is Lemma~\ref{lem:asym}(a).
\end{proof}

\begin{table}[ht]
\centering
\begin{tabular}{llccc}
\toprule
$s$ & $r$ & $N=2\times10^3$ & $N=3.2\times10^4$ & $N=5.12\times10^5$\\
\midrule
$0$ & $0.75$ & $0.693$ & $0.693$ & $0.693$\\
$0$ & $0.90$ & $0.693$ & $0.693$ & $0.693$\\
$0.10$ & $0.90$ & $1.033$ & $1.232$ & $1.486$\\
$0.25$ & $0.90$ & $1.840$ & $2.856$ & $4.630$\\
$0.50$ & $0.90$ & $4.865$ & $12.556$ & $35.626$\\
\bottomrule
\end{tabular}
\caption{The discovery parameter $b_1=\lambda p_1\tN$ of the heaviest type, $\theta=1/2$ (exact evaluation). At $s=0$ it is frozen at $\log2$. For $s>0$ it diverges like $N^s$ (Proposition~\ref{prop:b1}); two-point log--log fits over this range ($N=2\times10^3$ to $5.12\times10^5$) give exponents $0.066,0.166,0.359$ at $s=0.1,0.25,0.5$, i.e.\ about $0.66$--$0.72$ of $s$, for the finite-size reason explained in Remark~\ref{rem:caution}. (At $r=0.75$ the same fits give $0.086,0.219,0.457$.)}
\label{tab:b1}
\end{table}

\begin{remark}[A numerical caution]\label{rem:caution}
A log--log fit of $b_1$ against $N$ over a moderate range returns an exponent visibly below $s$, which invites the false conclusion that the exponent depends on $r$. It does not. The ratio $b_1/N^s$ decreases monotonically towards $(1-s)\alpha_{s,r,\theta}$, but slowly, because the relative error in $H^{(a)}_N\sim N^{1-a}/(1-a)$ decays only like $N^{a-1}$. At $s=0.5$ we find $b_1/N^s=0.1522,\ 0.1385,\ 0.1312,\ 0.1272$ at $N=10^4,\dots,10^7$ for $r=0.75$ (limit $0.1223$), but $0.0833,\ 0.0603,\ 0.0464,\ 0.0374$ for $r=0.9$ (limit $0.0152$). The effect is strongest as $r\uparrow1$, where $H^{(r)}_N$ converges slowest; the same effect appears in Remark~\ref{rem:slow}.
\end{remark}

Proposition~\ref{prop:b1} controls only the heaviest type. Once it is resolved, the remaining types still fluctuate, and the speed of the Gaussian approximation is governed by the third absolute moments of the whole array. The Berry--Esseen inequality gives an upper bound in terms of these moments.

\begin{proposition}[Berry--Esseen bound at the crossing time]\label{prop:BE}
Let $0<s<1$, $0\le r<1$, $\theta\in(0,1)$, $S_N=(M_N(\tN)-\theta)/\sigma_N$, and
\[
\rho_N:=\frac{\sum_i\E|Y_i|^3}{\sigma_N^3}.
\]
There is an absolute constant $C_0$ such that $\sup_x|\P(S_N\le x)-\Phi(x)|\le C_0\rho_N$, and
\[
\rho_N\sim\frac{K_{s,r}}{J_{s,r}^{3/2}}\,N^{-1/2}.
\]
\end{proposition}

\begin{proof}
The first claim is the Berry--Esseen inequality for independent non-identically distributed summands \cite[Ch.~V, \S2]{Petrov}. The asymptotics follow from Lemma~\ref{lem:asym}(b),(d).
\end{proof}

Proposition~\ref{prop:BE} gives the eventual rate $N^{-1/2}$ but does not by itself show that convergence is slow: it is an upper bound, and its asymptotic constant is not a finite-$N$ prediction. At $r=0.9$ the constant $K_{s,r}/J_{s,r}^{3/2}$ equals approximately $1.05\times10^4$, $238$ and $87$ at $s=0.25$, $0.5$ and $0.75$, so at $s=0.25$, $N=10^6$ the asymptotic formula gives $\rho_N\approx10.5$, while the exact value is $1.29$ (and $0.98$ at $N=10^7$). What the exact $\rho_N$ does show is that the bound $C_0\rho_N$ is very weak at $s=0.25$ throughout the accessible range. The evidence that convergence is slow comes instead from the exact cumulants of the mass. Table~\ref{tab:BE} compares the simulated statistics of $\tauN$ with the exact skewness and excess kurtosis of the mass $S_N$ (computable from additivity of cumulants) and with $\rho_N$. At $s=0.25$ the exact mass statistics move away from $0$ over the whole range of the table. Continuing the exact computation to larger $N$ (Table~\ref{tab:largeN}) shows a genuine crossover: $|\skw(S_N)|$ and $\rho_N$ peak near $N\approx8\times10^5$ (at about $1.29$), the excess kurtosis peaks near $N\approx4\times10^6$ (at about $4.82$), and by $N=10^7$ all three are falling. At $s=0.5$ and $0.75$ all three decay. The mass and the quorum time have skewness of opposite sign, as the inversion \eqref{eq:duality} predicts. Their magnitudes differ at finite $N$ because the inversion is non-linear, but they follow the same trend.

\begin{table}[ht]
\centering
\begin{tabular}{lccc}
\toprule
$s$ & $N=2000$ & $N=8000$ & $N=32000$\\
\midrule
\multicolumn{4}{l}{\emph{$\tauN$, simulated: skewness / excess kurtosis}}\\
$0.25$ & $0.679\ /\ 0.587$ & $0.754\ /\ 0.815$ & $0.864\ /\ 1.303$\\
$0.50$ & $0.416\ /\ 0.481$ & $0.267\ /\ 0.195$ & $0.171\ /\ 0.123$\\
$0.75$ & $0.220\ /\ 0.055$ & $0.136\ /\ 0.035$ & $0.078\ /\ 0.023$\\
\midrule
\multicolumn{4}{l}{\emph{$S_N$, exact: skewness / excess kurtosis}}\\
$0.25$ & $-0.677\ /\ 0.266$ & $-0.843\ /\ 0.779$ & $-1.014\ /\ 1.497$\\
$0.50$ & $-0.677\ /\ 1.169$ & $-0.453\ /\ 0.648$ & $-0.277\ /\ 0.244$\\
$0.75$ & $-0.262\ /\ 0.168$ & $-0.162\ /\ 0.064$ & $-0.098\ /\ 0.024$\\
\midrule
\multicolumn{4}{l}{\emph{Lyapunov ratio $\rho_N$, exact}}\\
$0.25$ & $0.755$ & $0.884$ & $1.034$\\
$0.50$ & $0.705$ & $0.471$ & $0.288$\\
$0.75$ & $0.300$ & $0.186$ & $0.112$\\
\bottomrule
\end{tabular}
\caption{Approach to normality at $r=0.9$, $\theta=1/2$. Simulated statistics of $\tauN$ ($10^5$ replications per cell; standard errors at most $0.010$ for skewness and $0.042$ for excess kurtosis; the $s=0.25$ row is the same run as the $(0.25,0.9)$ row of Table~\ref{tab:sim}) against exact statistics of the mass at $\tN$ and the Lyapunov ratio of Proposition~\ref{prop:BE}. At $s=0.25$ none of the three has begun to converge by $N=3.2\times10^4$; Table~\ref{tab:largeN} continues the exact columns to $N=10^7$.}
\label{tab:BE}
\end{table}

\begin{remark}[Which types drive the upper tail]\label{rem:tails}
Long quorum times go with late heavy types in both regimes. At $N=1.6\times10^4$, $r=0.9$, $\theta=1/2$ ($2\times10^5$ replications), conditioning on the top $1\%$ of $\tauN$ raises the probability that type $1$ is still undiscovered at $\tN$ from $0.50$ to $1.00$ when $s=0$, and from $0.08$ to $0.92$ when $s=0.25$; the mean number of undiscovered types among $1,\dots,10$ rises from $5.0$ to $7.9$ and from $1.8$ to $3.7$ respectively. This is what Theorem~\ref{thm:tau-s0} predicts at $s=0$: a large $\tauN$ corresponds to a very negative value of $X$, i.e.\ to heavy types with $B_i=0$. The type that triggers the crossing need not be one of them: with $\iota$ its index, the frequency of $\iota\le10$ moves only from $0.194$ to $0.164$ at $s=0$, and from $0.176$ to $0.248$ at $s=0.25$. What separates the two regimes is the baseline: at $s=0$ type $1$ is undiscovered at $\tN$ with probability $1-\theta$ for every $N$, whereas for $s>0$ this probability is $e^{-b_1}\to0$ (Proposition~\ref{prop:b1}), so late heavy types, and the right tail they produce, become rare as $N$ grows.
\end{remark}

\begin{table}[ht]
\centering
\begin{tabular}{lp{0.62\textwidth}}
\toprule
Region & Behaviour of $\tauN$\\
\midrule
$s=0$, $0\le r\le1/2$ & Gaussian, scale $\nw$ (Theorem~\ref{thm:gauss-s0})\\
$s=0$, $1/2<r\le1$ & Non-Gaussian: standardised limit $-X$, smooth density (Theorem~\ref{thm:tau-s0})\\
$s=0$, $r>1$ & $\lambda\tauN/N\to$ non-degenerate random hitting time (Proposition~\ref{prop:r>1})\\
$0<s<1$, $0\le r<1$ & Gaussian (Theorem~\ref{thm:zipf-tau}); slow crossover for small $s$ (Table~\ref{tab:BE})\\
$s\ge1$, or $s>0$ and $r\ge1$ & Not treated here\\
\bottomrule
\end{tabular}
\caption{Phase structure of the decoupled Zipf family, $\theta\in(0,1)$ fixed.}
\label{tab:phase}
\end{table}

\begin{table}[ht]
\centering
\begin{tabular}{rccc}
\toprule
$N$ & $\skw(S_N)$ & $\exkurt(S_N)$ & $\rho_N$\\
\midrule
$5\times10^5$ & $-1.281$ & $3.64$ & $1.285$\\
$8\times10^5$ & $-1.292$ & $4.04$ & $1.295$\\
$10^6$ & $-1.291$ & $4.22$ & $1.294$\\
$2\times10^6$ & $-1.256$ & $4.65$ & $1.258$\\
$4\times10^6$ & $-1.169$ & $4.82$ & $1.171$\\
$6\times10^6$ & $-1.095$ & $4.73$ & $1.096$\\
$10^7$ & $-0.982$ & $4.42$ & $0.983$\\
$2\times10^7$ & $-0.810$ & $3.67$ & $0.810$\\
\bottomrule
\end{tabular}
\caption{Exact skewness and excess kurtosis of the standardised mass $S_N$ and the Lyapunov ratio $\rho_N$ at $(s,r)=(0.25,0.9)$, $\theta=1/2$, for large $N$ (continuing the exact columns of Table~\ref{tab:BE}). Skewness and $\rho_N$ peak near $N\approx8\times10^5$, the excess kurtosis near $4\times10^6$; by $N=10^7$ all three are decreasing, and they continue to fall at $2\times10^7$.}
\label{tab:largeN}
\end{table}

\section{The Lindeberg condition at the crossing time}\label{sec:lindeberg}

In this section the profiles $p,w$ are arbitrary. As in Lemma~\ref{lem:asym}, let $\xi_i=\mathbf 1\{T_i\le\tN\}$, $Y_i=w_i(\xi_i-q_i)$, $v_i=w_i^2q_i(1-q_i)$, so that $S_N:=(M_N(\tN)-\theta)/\sigma_N=\sigma_N^{-1}\sum_iY_i$. Everything below holds verbatim at any deterministic time $t$ with $\sigma_N(t)>0$, after centring at $m_N(t)$; Proposition~\ref{prop:equal} additionally requires the discovery probabilities to stay away from $0$ and $1$, as stated there.

\begin{definition}\label{def:LN}
For $\varepsilon>0$ define the \emph{maximal variance share}, the \emph{Lindeberg sum}, the \emph{resolved-weight truncation sum} and the \emph{large-weight count}:
\begin{gather}
L_N:=\frac{\max_iv_i}{\sigma_N^2},\qquad \Lambda_N(\varepsilon):=\frac1{\sigma_N^2}\sum_i\E\bigl[Y_i^2\mathbf 1\{|Y_i|>\varepsilon\sigma_N\}\bigr],\notag\\
T_N(\varepsilon):=\frac1{\sigma_N^2}\sum_{i:\,w_i>\varepsilon\sigma_N}v_i,\qquad k_N(\varepsilon):=\#\{i\le N:\ w_i>\varepsilon\sigma_N\}.\label{eq:defs}
\end{gather}
\end{definition}

When $s=0$ all $q_i$ coincide and $L_N=\pi_N$. Once $s>0$ the maximum is typically attained at an intermediate index, one with $b_i$ of order $1$: at $s=0.5$, $r=0.75$, $N=10^6$ one has $\pi_N<10^{-50}$ while the maximal share is attained at $i=1744$. A small variance share does not by itself bound a truncated second moment, because a coordinate with $q_i$ close to $0$ or $1$ can be nearly deterministic yet take a large value on a rare event. The example of Proposition~\ref{prop:ref-example} shows this: there the heavy coordinates have $q_i=1/m\to0$, so $L_N\to0$, yet $\Lambda_N(\varepsilon)\to4/5$. The resolved-weight sum $T_N$ is the right bridge.

\begin{lemma}[Truncation sandwich]\label{lem:sandwich}
For every $\varepsilon>0$,
\[
\Lambda_N(\varepsilon)\le T_N(\varepsilon)\le2\Lambda_N(\varepsilon/2).
\]
Consequently $T_N(\varepsilon)\to0$ for every $\varepsilon>0$ if and only if the Lindeberg condition $\Lambda_N(\varepsilon)\to0$ holds for every $\varepsilon>0$.
\end{lemma}

\begin{proof}
Since $|Y_i|\le w_i$, the event $\{|Y_i|>\varepsilon\sigma_N\}$ is empty unless $w_i>\varepsilon\sigma_N$, which gives the first inequality. For the second (due to one of the referees), $Y_i$ takes the value $w_i(1-q_i)$ with probability $q_i$ and $-w_iq_i$ with probability $1-q_i$. If $q_i\le1/2$, the first value has modulus at least $w_i/2$, and it contributes $q_iw_i^2(1-q_i)^2=v_i(1-q_i)\ge v_i/2$ to $\E[Y_i^2\mathbf 1\{|Y_i|>\varepsilon\sigma_N/2\}]$ whenever $w_i>\varepsilon\sigma_N$; the case $q_i>1/2$ is symmetric. Summing over $\{i:w_i>\varepsilon\sigma_N\}$ gives $T_N(\varepsilon)\le2\Lambda_N(\varepsilon/2)$.
\end{proof}

\begin{theorem}[Necessity of $L_N\to0$]\label{thm:nec}
If $S_N\dto\mathcal N(0,1)$, then $L_N\to0$. No assumption on the discovery probabilities is needed.
\end{theorem}

\begin{proof}
Suppose $S_N\dto\mathcal N(0,1)$ and, along a subsequence, $L_N\to c>0$. Let $i_N$ maximise $v_i$, and write $S_N=Z_N+R_N$ with $Z_N:=Y_{i_N}/\sigma_N$ and $R_N$ independent of $Z_N$; put $a_N:=w_{i_N}/\sigma_N$ and $q_N:=q_{i_N}$, so that $a_N^2q_N(1-q_N)=L_N$. Pass to a further subsequence with $q_N\to q_*\in[0,1]$.

\emph{Case $q_*\in(0,1)$.} Then $a_N\to a:=\sqrt{c/(q_*(1-q_*))}>0$ and $Z_N\dto Z:=a(\xi-q_*)$ with $\xi\sim$ Bernoulli$(q_*)$, a non-degenerate two-point law. Since $\Var R_N\le1$, $(R_N)$ is tight; along a further subsequence $R_N\dto R$. By independence, $(Z_N,R_N)$ converges jointly to independent $(Z,R)$, so $Z+R\sim\mathcal N(0,1)$. By Cram\'er's decomposition theorem \cite{Cramer}, $Z$ is Gaussian, a contradiction.

\emph{Case $q_*\in\{0,1\}$.} By symmetry ($\xi\mapsto1-\xi$) take $q_*=0$. Then $\P(Z_N\ne-a_Nq_N)=q_N\to0$ and $a_Nq_N=\sqrt{L_Nq_N/(1-q_N)}\to0$, so $Z_N\to0$ in probability and $R_N=S_N-Z_N\dto\mathcal N(0,1)$. But $\E R_N^2=1-L_N\to1-c$, and the second moment is lower semicontinuous under convergence in distribution, so $1\le1-c$, a contradiction.
\end{proof}

\begin{theorem}[Characterisation for the mass]\label{thm:char}
For arbitrary profiles, the following are equivalent:
\begin{enumerate}[label=(\alph*)]
\item $S_N\dto\mathcal N(0,1)$;
\item the Lindeberg condition: $\Lambda_N(\varepsilon)\to0$ for every $\varepsilon>0$;
\item $T_N(\varepsilon)\to0$ for every $\varepsilon>0$.
\end{enumerate}
Each of them implies $L_N\to0$.
\end{theorem}

\begin{proof}
(b)$\Leftrightarrow$(c) is Lemma~\ref{lem:sandwich}, and (b)$\Rightarrow$(a) is the Lindeberg--Feller theorem. Conversely, (a) implies $L_N\to0$ by Theorem~\ref{thm:nec}, i.e.\ Feller's negligibility condition $\max_iv_i/\sigma_N^2\to0$, and under that condition Feller's converse \cite[Ch.~IV, \S4]{Petrov} gives (b).
\end{proof}

Theorem~\ref{thm:char} is the classical Lindeberg--Feller theorem specialised to Bernoulli arrays. What the decoupled model adds is that the Lindeberg condition must be evaluated with the \emph{resolved} discovery probabilities $q_i$, as in $T_N$: a heavy coordinate counts only through its variance $v_i$, which is negligible once it is resolved. A convenient sufficient condition follows from the union bound $T_N(\varepsilon)\le k_N(\varepsilon)L_N$.

\begin{proposition}[Product condition]\label{prop:product}
If, for every $\varepsilon>0$,
\begin{equation}\label{eq:product}
k_N(\varepsilon)\,L_N\longrightarrow0,
\end{equation}
then $S_N\dto\mathcal N(0,1)$.
\end{proposition}

\begin{proof}
Each of the $k_N(\varepsilon)$ summands of $T_N(\varepsilon)$ is at most $L_N$; apply Theorem~\ref{thm:char}.
\end{proof}

\begin{proposition}[Equal discovery probabilities]\label{prop:equal}
Suppose that for each $N$ all discovery probabilities are equal, $q_i=q_N$, and that $\eta\le q_N\le1-\eta$ for some fixed $\eta>0$ (as at the crossing time when $s=0$, where $q_N=\theta$). Then $k_N(\varepsilon)<1/(\varepsilon^2q_N(1-q_N))\le1/(\varepsilon^2\eta(1-\eta))$, and the following are equivalent: $S_N\dto\mathcal N(0,1)$; $L_N\to0$; $\wst/\nw\to0$; \eqref{eq:product}.
\end{proposition}

\begin{proof}
Here $v_i/\sigma_N^2=w_i^2/\nw^2$ and $\sigma_N^2=q(1-q)\nw^2$, so $w_i>\varepsilon\sigma_N$ means $v_i/\sigma_N^2>\varepsilon^2q(1-q)$; summing over these $i$ gives the bound on $k_N(\varepsilon)$. Also $L_N=(\wst)^2/\nw^2$. Since $k_N$ is bounded, $L_N\to0$ implies \eqref{eq:product}, which implies normality (Proposition~\ref{prop:product}), which implies $L_N\to0$ (Theorem~\ref{thm:nec}).
\end{proof}

The bound on $q_N$ cannot be dropped. With equal weights $w_i=1/N$ and $q_N=\mu/N$ one has $L_N=1/N\to0$, but $M_N=\mathrm{Bin}(N,\mu/N)/N$ and $S_N$ converges to the standardised Poisson$(\mu)$ law: here $w_i/\sigma_N\to\mu^{-1/2}$, so $k_N(\varepsilon)=N$ for $\varepsilon<\mu^{-1/2}$ and the Lindeberg condition fails, in agreement with Theorem~\ref{thm:char}.

In particular, at the crossing time with $\theta$ fixed (where equal discovery probabilities must all equal $\theta$), any example separating \eqref{eq:product} from normality needs heterogeneous discovery probabilities; one is given in Proposition~\ref{prop:product-not-nec}. At other deterministic times equal probabilities tending to $0$ can also separate them: with every $q_i=n^{-2}$, one type of variance share $1/n$, $n-1$ types of share $n^{-2}$ and $n^4$ equal types sharing the rest, $T_N(\varepsilon)\to0$, so $S_N$ is asymptotically normal, while $k_N(\varepsilon)L_N=1$ for every $\varepsilon<1$.

\begin{remark}[The standardisation matters]\label{rem:std}
Theorems~\ref{thm:nec} and \ref{thm:char} concern $S_N$, the mass standardised by its own mean and standard deviation. They do not extend to arbitrary affine normalisations. Let $\theta=1/4$, $N=n+1$, and at a time $t^*$ give one type $(w,q)=(1/2,1/n)$ and $n$ types $(w,q)=(1/(2n),1/2-1/n)$, realised as in Proposition~\ref{prop:product-not-nec}. Then $\sum_iw_iq_i=1/4$, so $t^*=\tN$, and $\sigma_N^2\sim5/(16n)$, with the heavy type carrying variance share $L_N\to4/5$. Since the heavy type is found with probability $1/n\to0$, $4\sqrt n\,(M_N(t^*)-\theta)\dto\mathcal N(0,1)$: the mass is asymptotically normal under the normalisation $4\sqrt n$, although $L_N\not\to0$ and $S_N\dto\mathcal N(0,1/5)$. The quorum time is asymptotically normal as well, on the scale $\sqrt n(\tauN/t^*-1)$. Within the Zipf family on $\mathcal R$ this phenomenon does not occur. For $0<s<1$ (with $0\le r<1$), or $s=0$ and $r\le1/2$, one has $L_N\to0$ and $S_N\dto\mathcal N(0,1)$ (Corollary~\ref{cor:class}). For $s=0$ and $r>1/2$, $S_N$ converges to the non-degenerate, non-Gaussian law of $X/\sqrt{\theta(1-\theta)}$ (Theorem~\ref{thm:atomic}, Proposition~\ref{prop:X}), so by the convergence of types theorem \cite[Theorem 14.2]{Billingsley} no affine normalisation of the mass has a non-degenerate Gaussian limit.
\end{remark}

\section{The Zipf family with \texorpdfstring{$0<s<1$}{0<s<1}}\label{sec:zipf}

\begin{lemma}[Extremal share and large-weight count]\label{lem:LN}
Let $0<s<1$, $0\le r<1$, $\theta\in(0,1)$ and $\varepsilon>0$. Then $L_N\sim G_{s,r}/(J_{s,r}N)$, and
\[
k_N(\varepsilon)\sim\bigl(\varepsilon\sqrt{J_{s,r}}\bigr)^{-1/r}N^{1-\frac1{2r}}\quad(1/2<r<1),\qquad
\limsup_N k_N(\varepsilon)\le\frac1{\varepsilon^2J_{s,r}}\quad(r=1/2),
\]
and $k_N(\varepsilon)=0$ for all large $N$ if $0\le r<1/2$.
\end{lemma}

\begin{proof}
The first claim is Lemma~\ref{lem:asym}(b),(c). For $k_N$, $w_i>\varepsilon\sigma_N$ reads $i^{-r}>\varepsilon\sigma_NH^{(r)}_N$, and by Lemma~\ref{lem:asym}(b) and $H^{(r)}_N\sim N^{1-r}/(1-r)$,
\[
\varepsilon\sigma_NH^{(r)}_N=\varepsilon\sqrt{J_{s,r}}\,N^{\frac12-r}(1+o(1)).
\]
For $r>1/2$ this gives $k_N=\lfloor(\varepsilon\sigma_NH^{(r)}_N)^{-1/r}\rfloor$ (up to a boundary term) $\sim(\varepsilon\sqrt{J_{s,r}})^{-1/r}N^{1-1/(2r)}$. For $r=1/2$ the right-hand side tends to $\varepsilon\sqrt{J_{s,r}}$, so $k_N$ is eventually at most the number of integers $i<(\varepsilon^2J_{s,r})^{-1}(1+o(1))$. For $r<1/2$ it tends to $\infty$, while $i^{-r}\le1$, so the count is eventually $0$. (For $r=0$, $w_i=1/N$ and $\sigma_N\asymp N^{-1/2}$, with the same conclusion.)
\end{proof}

\begin{theorem}[Normality of the mass]\label{thm:zipf-mass}
Let $0<s<1$, $0\le r<1$, $\theta\in(0,1)$ and $\varepsilon>0$. Then
\[
k_N(\varepsilon)L_N\sim\frac{G_{s,r}}{J_{s,r}}\bigl(\varepsilon\sqrt{J_{s,r}}\bigr)^{-1/r}N^{-\frac1{2r}}\quad(1/2<r<1),\qquad k_N(\varepsilon)L_N=O(N^{-1})\quad(r=1/2),
\]
and $k_N(\varepsilon)L_N=0$ for large $N$ when $r<1/2$. In all cases \eqref{eq:product} holds, the Lindeberg condition holds, and $S_N\dto\mathcal N(0,1)$.
\end{theorem}

\begin{proof}
Multiply the asymptotics of Lemma~\ref{lem:LN} and apply Proposition~\ref{prop:product}.
\end{proof}

\begin{theorem}[Normality of the quorum time]\label{thm:zipf-tau}
Let $0<s<1$, $0\le r<1$ and $\theta\in(0,1)$. Then
\[
\frac{m_N'(\tN)}{\sigma_N}\,(\tauN-\tN)\dto\mathcal N(0,1),\qquad \frac{\sigma_N}{m_N'(\tN)}\sim\frac{\sqrt{J_{s,r}}}{\lambda(1-s)D_{s,r}}\,N^{1/2}.
\]
In particular, on the diagonal $r=s\in(0,1)$ the aligned model of \cite{MS} has Gaussian fluctuations of order $N^{1/2}$ about $\tN\sim N\alpha_{s,s,\theta}/\lambda$.
\end{theorem}

\begin{proof}
We apply Lemma~\ref{lem:linear} with $Y\sim\mathcal N(0,1)$, using Theorem~\ref{thm:zipf-mass}. By Lemma~\ref{lem:asym}(b),(e), $h_N=\sigma_N/m_N'(\tN)$ has the stated asymptotics, so $h_N/\tN\asymp N^{-1/2}\to0$, and every $t$ with $|t-\tN|\le|u|h_N$ satisfies $|t/\tN-1|\le\eta_N:=|u|h_N/\tN\to0$. Hence, by Lemma~\ref{lem:asym}(e), $h_N^2\sup|m_N''|=O(N\cdot\lambda^{-2}\cdot\lambda^2N^{-2})=O(N^{-1})=o(\sigma_N)$, since $\sigma_N\asymp N^{-1/2}$; this is (i). For (ii), apply \eqref{eq:incvar} with $t_1=\min(\tN,\tN+uh_N)$, which lies in the window: the increment variance is at most $|u|h_N\sum_iw_i^2\lambda p_ie^{-\lambda p_it_1}=O(N^{1/2}\lambda^{-1}\cdot\lambda N^{-2})=O(N^{-3/2})=o(\sigma_N^2)$.
\end{proof}

The centring in Theorem~\ref{thm:zipf-tau} is the finite-$N$ crossing time $\tN$, and in general it cannot be replaced by its first-order approximation $N\alpha_{s,r,\theta}/\lambda$: the relative error of that approximation decays only like the relative error of $H^{(r)}_N\sim N^{1-r}/(1-r)$, which is slower than the relative fluctuation $N^{-1/2}$ when $r>1/2$. At $(s,r)=(0.5,0.75)$, $\theta=1/2$, one finds $\lambda\tN/(N\alpha_{s,r,\theta})-1=0.130$, $0.072$, $0.040$ at $N=10^5$, $10^6$, $10^7$, whereas the standard deviation of $\tauN/\tN$ is $0.011$, $0.0035$, $0.0011$.

\begin{remark}
Without the factor $e^{-\lambda p_it_1}$ in \eqref{eq:incvar} the increment bound would be $|u|h_N\sum_iw_i^2\lambda p_i$, which for $2r+s>1$ is dominated by the small indices and is of order $N^{1/2}\cdot N^{2r+s-3}$; relative to $\sigma_N^2\asymp N^{-1}$ this is $N^{2r+s-3/2}$, which does not vanish when $2r+s\ge3/2$. The heavy types have $\lambda p_i\tN=b_i\gg1$, so they are already resolved throughout the window, and the factor $e^{-\lambda p_it_1}$ removes them. This is the compensation mechanism once more.
\end{remark}

\begin{table}[ht]
\centering
\begin{tabular}{llrcrccc}
\toprule
$s$ & $r$ & $N$ & $L_N$ & $k_N$ & $T_N$ & $\Lambda_N$ & $k_NL_N$\\
\midrule
$0.50$ & $0.75$ & $10^4$ & $0.00565$ & $134$ & $0.4754$ & $0.3500$ & $0.757$\\
$0.50$ & $0.75$ & $10^5$ & $0.00068$ & $270$ & $0.1370$ & $0.1188$ & $0.184$\\
$0.50$ & $0.75$ & $10^6$ & $0.00008$ & $561$ & $0.0080$ & $0.0079$ & $0.042$\\
$0.75$ & $0.75$ & $10^6$ & $0.00003$ & $846$ & $0.0000$ & $0.0000$ & $0.023$\\
$0.75$ & $0.90$ & $10^6$ & $0.00030$ & $593$ & $0.0554$ & $0.0511$ & $0.179$\\
$0$ & $0.75$ & $10^6$ & $0.38309$ & $28$ & $0.8573$ & $0.7749$ & $10.73$\\
$0$ & $1.20$ & $10^6$ & $0.72289$ & $10$ & $0.9808$ & $0.9527$ & $7.229$\\
\bottomrule
\end{tabular}
\caption{The quantities of Definition~\ref{def:LN} at $\varepsilon=0.1$, $\theta=1/2$ (exact evaluation). In the first five rows (Gaussian limit) $\Lambda_N\le T_N\le k_NL_N\to0$. In the last two ($s=0$, $r>1/2$), $L_N$ is bounded away from $0$ and the limit is not Gaussian (Theorem~\ref{thm:atomic}).}
\label{tab:LN}
\end{table}

\begin{table}[ht]
\centering
\begin{tabular}{llcccc}
\toprule
$s$ & $r$ & fitted $L_N$ & fitted $k_N$ & predicted $k_N$ & $k_NL_N$: fitted / predicted\\
\midrule
$0.50$ & $0.60$ & $N^{-0.987}$ & $N^{0.164}$ & $N^{0.167}$ & $N^{-0.823}$ / $N^{-0.833}$\\
$0.50$ & $0.75$ & $N^{-0.937}$ & $N^{0.311}$ & $N^{0.333}$ & $N^{-0.626}$ / $N^{-0.667}$\\
$0.75$ & $0.60$ & $N^{-0.989}$ & $N^{0.164}$ & $N^{0.167}$ & $N^{-0.825}$ / $N^{-0.833}$\\
$0.75$ & $0.75$ & $N^{-0.945}$ & $N^{0.314}$ & $N^{0.333}$ & $N^{-0.631}$ / $N^{-0.667}$\\
\bottomrule
\end{tabular}
\caption{Fitted versus predicted exponents (Lemma~\ref{lem:LN}, Theorem~\ref{thm:zipf-mass}) from exact evaluation at $N=10^4,10^5,10^6$, $\theta=1/2$, $\varepsilon=0.1$.}
\label{tab:exp}
\end{table}

\begin{remark}[Slow convergence near $r=1$]\label{rem:slow}
The agreement in Table~\ref{tab:exp} degrades as $r\uparrow1$: at $(s,r)=(0.5,0.9)$ the fitted decay of $k_NL_N$ is $N^{-0.41}$ (and $N^{-0.42}$ at $(0.75,0.9)$) against the predicted $N^{-0.556}$, and at $(s,r)=(0.25,0.9)$ the fitted value is nearly $0$ over the accessible range. This is a finite-size effect, not a failure of Theorem~\ref{thm:zipf-mass}, and its sources can be identified exactly. Write $J_{s,r}(c'):=\int_0^1x^{-2r}g(c'x^{-s})\,dx$, so that $J_{s,r}=J_{s,r}(c)$, and $\kappa_N:=N^{1-r}/((1-r)H^{(r)}_N)\to1$. Since $w_i=(1-r)\kappa_NN^{-1}x_i^{-r}$ and $b_i=c_Nx_i^{-s}$ exactly (Lemma~\ref{lem:asym}), $N\sigma_N^2=(1-r)^2\kappa_N^2\,N^{-1}\sum_ix_i^{-2r}g(c_Nx_i^{-s})$, and the Riemann sum here agrees with $J_{s,r}(c_N)$ to four decimals for $(s,r)=(0.5,0.9)$ and $N=10^5,10^6,10^7$. The continuum approximation is therefore not the issue; the slow approach of $N\sigma_N^2$ to its limit $(1-r)^2J_{s,r}=9.74$ comes from two finite-$N$ constants. First, $c_N=0.060$, $0.046$, $0.037$ is still far above $c=0.0152$ (Remark~\ref{rem:caution}), and since $J_{s,r}(\cdot)$ is decreasing this gives $J_{s,r}(c_N)/J_{s,r}=0.110$, $0.167$, $0.236$. Second, the weight normalisation gives $\kappa_N^2=2.03$, $1.72$, $1.52$. Their product reproduces the exact values $N\sigma_N^2=2.17$, $2.80$, $3.49$. Both constants converge at the rate of the relative error of $H^{(a)}_N\sim N^{1-a}/(1-a)$, which is only $N^{a-1}$, hence very slowly when $r$ is close to $1$. The finite-$N$ variance profile differs accordingly from its limiting shape: at $N=10^6$ the largest $v_i$ is attained at $i=158$ and half of $\sigma_N^2$ is carried by $i\le739$.
\end{remark}

\section{Classification within the Zipf family, and separating examples}\label{sec:class}

\begin{corollary}[Classification]\label{cor:class}
Let $\mathcal R:=\{(0,r):r\ge0\}\cup\bigl((0,1)\times[0,1)\bigr)$ and $\theta\in(0,1)$. For $(s,r)\in\mathcal R$ the following are equivalent:
\begin{enumerate}[label=(\alph*)]
\item $S_N=(M_N(\tN)-\theta)/\sigma_N\dto\mathcal N(0,1)$;
\item there are $a_N\in\R$ and $b_N>0$ with $(\tauN-a_N)/b_N\dto\mathcal N(0,1)$;
\item $L_N\to0$;
\item the Lindeberg condition holds (equivalently, $T_N(\varepsilon)\to0$ for every $\varepsilon>0$);
\item \eqref{eq:product} holds;
\item $s>0$, or $s=0$ and $r\le1/2$.
\end{enumerate}
When they hold one may take $a_N=\tN$ and $b_N=\sigma_N/m_N'(\tN)$.
\end{corollary}

\begin{proof}
(f)$\Rightarrow$(a),(b),(e): Theorem~\ref{thm:gauss-s0} together with Proposition~\ref{prop:equal} for $s=0$, and Theorems~\ref{thm:zipf-mass} and \ref{thm:zipf-tau} for $s>0$. (e)$\Rightarrow$(a)$\Leftrightarrow$(d)$\Rightarrow$(c): Proposition~\ref{prop:product} and Theorem~\ref{thm:char}. (c)$\Rightarrow$(f): if $s=0$ then $L_N=1/H^{(2r)}_N$, which tends to $0$ only if $r\le1/2$. (b)$\Rightarrow$(f): if $s=0$ and $1/2<r\le1$, (b) fails by Theorem~\ref{thm:tau-s0}; if $s=0$ and $r>1$, by Proposition~\ref{prop:r>1}.
\end{proof}

Outside the Zipf family the conditions separate in both directions.

\begin{proposition}[The product condition is not necessary]\label{prop:product-not-nec}
Fix $\theta\in(0,1)$. For all sufficiently large integers $n$ (large enough that the weights below are positive and $\delta_C<1$) let $N=3n$, $\delta=e^{-n}$, $a=\theta-1/(2n)$, and consider three blocks of $n$ types each, with weights and discovery probabilities at a time $t^*$ given by
\begin{align*}
&\text{(A)}\quad w=\frac an,\quad q=1-\delta; \qquad\qquad \text{(B)}\quad w=n^{-2},\quad q=\tfrac12;\\
&\text{(C)}\quad w=\frac{1-a-1/n}{n},\quad q=\delta_C:=\frac{a\delta}{1-a-1/n}.
\end{align*}
Set $\ell_i:=-\log(1-q_i)$, $p_i:=\ell_i/\sum_j\ell_j$ and $\lambda t^*:=\sum_j\ell_j$, so that $\P(T_i\le t^*)=q_i$. Then $\sum_iw_i=1$, $m_N(t^*)=\theta$ (so $t^*=\tN$), and, for every fixed $\varepsilon>0$,
\[
L_N\sim\frac1n\to0,\qquad k_N(\varepsilon)=2n\ \text{ for large }n,\qquad k_N(\varepsilon)L_N\to2,
\]
while $T_N(\varepsilon)=O(n^2e^{-n})\to0$. Hence $S_N\dto\mathcal N(0,1)$, and moreover $\sqrt n\log2\,(\tauN/t^*-1)\dto\mathcal N(0,1)$.
\end{proposition}

\begin{proof}
The identities $\sum w_i=a+n^{-1}+(1-a-n^{-1})=1$ and $\sum w_iq_i=a(1-\delta)+(2n)^{-1}+a\delta=\theta$ are direct. The block variances are $n(a/n)^2\delta(1-\delta)=O(\delta/n)$ for (A), $n\cdot n^{-4}/4=n^{-3}/4$ for (B) and $O(\delta/n)$ for (C), so $\sigma_N^2=\frac14n^{-3}(1+O(n^2\delta))$. Hence $L_N=(n^{-4}/4)/\sigma_N^2\sim1/n$; the share of each individual type in blocks (A) and (C) is $O(n\delta)$, so each of these blocks has total share $O(n^2\delta)$. The ratios to $\sigma_N$ are $w_A/\sigma_N\sim2\theta\sqrt n\to\infty$, $w_C/\sigma_N\sim2(1-\theta)\sqrt n\to\infty$ and $w_B/\sigma_N\sim2/\sqrt n\to0$, so for fixed $\varepsilon$ eventually exactly blocks (A) and (C) are counted: $k_N(\varepsilon)=2n$, and $T_N(\varepsilon)$ is their combined share, $O(n^2\delta)$. Normality of $S_N$ follows from Theorem~\ref{thm:char}.

For the quorum time, at $t^*(1+v)$ the discovery probabilities are $1-(1-q_i)^{1+v}$, so
\begin{align*}
m_N(t^*(1+v))-\theta&=\sum_iw_i(1-q_i)\bigl(1-(1-q_i)^v\bigr)\\
&=\frac{1-2^{-v}}{2n}+O(e^{-n/2})\qquad(|v|\le1/2),
\end{align*}
the (A) and (C) terms being $O(\delta^{1/2})$. Put $v=uh$ with $h:=n^{-1/2}/\log2$, so $(m_N(t^*(1+uh))-\theta)/\sigma_N=u+O(n^{-1/2})$. The increment over the window has variance at most $\sum_iw_i^2\varpi_i$, where $\varpi_i$ is the probability that $T_i$ falls in the window; this bound is $O(n^{-3}h)$ from (B) and exponentially small from (A) and (C), hence $o(\sigma_N^2)$. Lemma~\ref{lem:inversion}, applied with time scale $t^*h$, shows that $(\tauN/t^*-1)/h$ converges in distribution to $-Z$, where $Z\sim\mathcal N(0,1)$.
\end{proof}

Table~\ref{tab:examples} confirms the statement numerically. The choice $\delta=e^{-n}$ matters: with a polynomially small $\delta$, say $n^{-3}$, the same construction still gives convergence in distribution, but the rare large jumps of blocks (A) and (C) make the fourth cumulant of $S_N$ tend to $16\theta(\theta^3+(1-\theta)^3)$ (equal to $2$ at $\theta=1/2$) instead of $0$. Heterogeneous clocks are essential here: by Proposition~\ref{prop:equal}, no example with equal discovery probabilities can separate \eqref{eq:product} from normality.

The next example, due to one of the referees, shows that the necessary condition $L_N\to0$ is not sufficient.

\begin{proposition}[$L_N\to0$ is not sufficient]\label{prop:ref-example}
Let $\theta=1/4$, $N=m+m^2$, and at a time $t^*$ prescribe $(w_i,q_i)=(1/(2m),1/m)$ for $m$ types and $(1/(2m^2),1/2-1/m)$ for the remaining $m^2$ types, realised as in Proposition~\ref{prop:product-not-nec} by $p_i\propto-\log(1-q_i)$. Then $\sum_iw_iq_i=\theta$, so $t^*=\tN$, and $L_N\sim4/(5m)\to0$. However, with $P\sim$ Poisson$(1)$ and $Z\sim\mathcal N(0,1)$ independent, for each fixed $u$
\[
4m\bigl(M_N(t^*(1+u/m))-\theta\bigr)\dto2(P-1)+Z+u\log2,
\]
so $S_N\dto(2(P-1)+Z)/\sqrt5$ and $m(\tauN/t^*-1)\dto-(2(P-1)+Z)/\log2$. Neither limit is Gaussian. Here $\Lambda_N(\varepsilon)\to4/5$ for all small $\varepsilon$.
\end{proposition}

\begin{proof}
The heavy block contributes $\frac1{2m}(\mathrm{Bin}(m,q_1(u))-1)$ with $q_1(u)=1-(1-1/m)^{1+u/m}=1/m+O(m^{-2})$, and $4m$ times this tends to $2(P-1)$ by the Poisson limit theorem. The light block contributes $\frac1{2m^2}(\mathrm{Bin}(m^2,q_2(u))-m^2q_2)$ with $q_2(u)-q_2=\frac{\log2}{2}\frac um+O(m^{-2})$. Its centred part times $4m$ tends to $Z$ by the central limit theorem, and its mean shift times $4m$ tends to $u\log2$. The two blocks are independent. At $u=0$, $\sigma_N^2\sim5/(16m^2)$, which gives the limit of $S_N$; Lemma~\ref{lem:inversion} (the limit has a continuous distribution function) gives the hitting-time statement. The limits are not Gaussian, since their third cumulant is a non-zero multiple of $\kappa_3(P)=1$. The heavy block carries variance share $4/5$ and $w/\sigma_N\to2/\sqrt5$, which gives $\Lambda_N(\varepsilon)\to4/5$ for $\varepsilon<2/\sqrt5$.
\end{proof}

\begin{table}[ht]
\centering
\begin{tabular}{lcccccc}
\toprule
\multicolumn{7}{l}{\emph{Proposition~\ref{prop:product-not-nec}, $\theta=1/2$, $\varepsilon=0.1$}}\\
$n$ & $L_N$ & $k_N$ & $k_NL_N$ & $T_N$ & skew$(S_N)$ & exkurt$(S_N)$\\
\midrule
$10^3$ & $1.00\times10^{-3}$ & $2000$ & $2.00$ & $<10^{-300}$ & $0$ & $-0.0020$\\
$10^4$ & $1.00\times10^{-4}$ & $20000$ & $2.00$ & $<10^{-300}$ & $0$ & $-0.0002$\\
$10^5$ & $1.00\times10^{-5}$ & $200000$ & $2.00$ & $<10^{-300}$ & $0$ & $-0.00002$\\
\midrule
\multicolumn{7}{l}{\emph{Proposition~\ref{prop:ref-example}, $\theta=1/4$, $\varepsilon=0.1$}}\\
$m$ & $L_N$ & $k_N$ & $k_NL_N$ & $\Lambda_N$ & skew$(S_N)$ & exkurt$(S_N)$\\
\midrule
$30$ & $0.0265$ & $30$ & $0.795$ & $0.769$ & $0.674$ & $0.528$\\
$100$ & $0.0080$ & $100$ & $0.798$ & $0.790$ & $0.703$ & $0.606$\\
$300$ & $0.0027$ & $300$ & $0.799$ & $0.797$ & $0.711$ & $0.629$\\
$1000$ & $0.0008$ & $1000$ & $0.800$ & $0.799$ & $0.714$ & $0.637$\\
limit & $0$ & & $0.8$ & $0.8$ & $0.716$ & $0.64$\\
\bottomrule
\end{tabular}
\caption{Exact evaluation of the two separating examples. Skewness and excess kurtosis of $S_N$ are exact (additivity of cumulants). In the first example $S_N$ is asymptotically normal although $k_NL_N\to2$ (the excess kurtosis equals that of the binomial block (B), $-2/n$). In the second, $L_N\to0$ but the Lindeberg sum tends to $4/5$ and $S_N$ converges to $(2(P-1)+Z)/\sqrt5$, with skewness $8/5^{3/2}$ and excess kurtosis $16/25$.}
\label{tab:examples}
\end{table}

\begin{remark}[What the examples show]\label{rem:gap}
For general profiles the picture is therefore complete at the level of the mass: the Lindeberg condition (equivalently $T_N\to0$) is necessary and sufficient; $L_N\to0$ is necessary but not sufficient, the gap consisting of coordinates that carry a non-negligible share of the variance through rare large values (weights $w_i\gtrsim\sigma_N$ with $q_i\to0$ or $1$). When $w_i\asymp\sigma_N$ this gives a Poisson component, as in Proposition~\ref{prop:ref-example}. When $w_i\gg\sigma_N$ the large values disappear in the limit together with their variance: in Proposition~\ref{prop:product-not-nec} with $\delta=n^{-2}$ instead of $e^{-n}$, one has $L_N\to0$, the Lindeberg condition fails, and $S_N\dto\mathcal N(0,1/(1+4\theta))$; and \eqref{eq:product} is sufficient but not necessary, the gap being many large but nearly deterministic coordinates (in Proposition~\ref{prop:product-not-nec}, block (A) is discovered with probability close to $1$ and block (C) with probability close to $0$; only the former is ``resolved'' in the sense of Section~\ref{sec:phase}). Within the Zipf family neither gap occurs on $\mathcal R$ (Corollary~\ref{cor:class}). Transferring the general mass-level criterion to the quorum time requires the regularity conditions of Lemma~\ref{lem:linear}, which we have verified for the Zipf family with $s=0$, $r\le1$ and with $0<s<1$, $0\le r<1$, but not in general (for $s=0$, $r>1$ the linearisation fails, Remark~\ref{rem:r2}, and Proposition~\ref{prop:r>1} is used instead).
\end{remark}

\section{Discussion and open problems}\label{sec:discussion}

The decoupled model corrects a natural but misleading reading of the aligned theory. In the aligned model of \cite{MS} the first-order behaviour changes at $s=1$, the edge of the diffuse range; the weights are atomic for $s>1$ \cite[Definition 3.1, Remark 3.2]{MS} (logarithmic Zipf laws of this atomic type also arise in general urn schemes \cite{DP20}). This invites the interpretation that atomicity of the weights is the operative cause of non-normality. Sections~\ref{sec:s0}--\ref{sec:zipf} show that this is not so, for two reasons:
\begin{itemize}
\item \emph{The boundary is not the edge of the diffuse range.} At $s=0$ normality fails for every $r>1/2$, while the weight profile is diffuse ($\wst=1/H^{(r)}_N\to0$) for all $r\le1$. What matters at $s=0$ is the $\ell^2$ criterion $\wst/\nw\to0$, not $\wst\to0$. The non-Gaussian limit for $1/2<r\le1$ is moreover a smooth law, not an atomic one.
\item \emph{The boundary is not weight-determined.} Activity concentrated on the heavy types restores normality at fixed $r$ (Theorem~\ref{thm:zipf-tau}), while the same activity exponent with the opposite ordering does not (Proposition~\ref{prop:reversed}): what matters is the joint behaviour of $p$ and $w$, through the resolved probabilities $q_i$. On the diagonal, Theorem~\ref{thm:zipf-tau} gives Gaussian fluctuations for the aligned model for all $0<s<1$; we stress that this is a new result, not a consequence of the first-order theory of \cite{MS}.
\end{itemize}

\subsection*{Open problems}
\begin{itemize}
\item \emph{The remaining regions.} The fluctuations of $\tauN$ for $s\ge1$, and for $s>0$ with $r\ge1$, are not treated here. This includes the aligned model at the critical exponent $s=r=1$, where \cite[Theorem 6.3]{MS} establishes the first-order limit and the fluctuation law remains open.
\item \emph{Moments for $s>0$.} Theorem~\ref{thm:zipf-tau} is a statement about convergence in distribution. Convergence of moments of the standardised quorum time, proved for $s=0$ in Proposition~\ref{prop:moments}, is not proved for $0<s<1$; the simulated skewness and kurtosis in Tables~\ref{tab:sim} and \ref{tab:BE} are consistent with it but do not establish it.
\item \emph{Rates for the quorum time.} Proposition~\ref{prop:BE} gives an upper bound for the mass, whose asymptotic constant is far from finite-$N$ values for small $s$. Sharp finite-$N$ bounds, and a rate for $\tauN$ itself with constants uniform as $s\downarrow0$, would make the crossover of Section~\ref{sec:crossover} fully quantitative.
\item \emph{General profiles.} Theorem~\ref{thm:char} characterises normality of the mass for arbitrary profiles. Natural sufficient conditions on $(p,w)$ under which the hypotheses of Lemma~\ref{lem:linear} hold, so that the characterisation transfers to $\tauN$, remain to be found.
\end{itemize}

\section*{Acknowledgements}
We thank the two referees for careful and constructive reports. 

\section*{Declarations}
\noindent\textbf{Ethics approval.} Not applicable. This is a theoretical study in probability theory; it involves no human participants, no animal subjects, and no personal or sensitive data.

\noindent\textbf{Funding.} Not applicable. No funding was received for conducting this study.

\noindent\textbf{Competing interests.} The authors declare that they have no competing interests.

\noindent\textbf{Data and code availability.} No datasets were generated or analysed. The numerical results are produced from the models defined in the text. Exact entries (Tables~\ref{tab:kurt}, \ref{tab:pi}, \ref{tab:b1}, \ref{tab:LN}, \ref{tab:exp}, \ref{tab:examples}, the exact parts of Table~\ref{tab:BE}, and the values quoted in the text) come from direct evaluation of finite sums. Simulated entries (Table~\ref{tab:sim}, the simulated part of Table~\ref{tab:BE}, Figures~\ref{fig:hist}--\ref{fig:heat} and Remark~\ref{rem:tails}) come from an exact simulation of $\tauN$ by weighted selection, with the number of replications stated with each result. The code is available from the authors on request.

\noindent\textbf{Author contributions.} All authors contributed to the conception of the study, the mathematical analysis, and the writing of the manuscript, and approved the final version.

\end{document}